\documentclass[11pt,a4paper,twoside]{article}
\usepackage[T1]{fontenc}
\usepackage{amsmath,amssymb,amsthm}
\usepackage{mathpazo,courier}
\usepackage[english]{babel}
\usepackage{microtype}
\usepackage{booktabs}
\usepackage{float}
\usepackage[a4paper,textwidth=158mm,textheight=238mm,centering,
            headheight=14pt,headsep=8mm,footskip=11mm]{geometry}
\usepackage{xcolor,fancyhdr}
\usepackage{indentfirst}
\definecolor{ink}{RGB}{22,56,87}
\usepackage[colorlinks,linkcolor=ink,citecolor=ink,urlcolor=ink,
 bookmarksnumbered=true,pdfdisplaydoctitle=true,
 pdftitle={A proof of the slow-dispersal conjecture for three competing species},
 pdfauthor={Yingchun Qi and Yantao Wang},
 pdfsubject={Global convergence for arbitrary strictly ordered diffusion rates}]{hyperref}

\allowdisplaybreaks[1]
\numberwithin{equation}{section}

\newtheorem{theorem}{Theorem}[section]
\newtheorem{conjecture}[theorem]{Conjecture}
\newtheorem{lemma}[theorem]{Lemma}
\newtheorem{proposition}[theorem]{Proposition}
\theoremstyle{remark}
\newtheorem{remark}[theorem]{Remark}

\newcommand{\Om}{\overline{\Omega}}
\newcommand{\R}{\mathbb R}
\newcommand{\NN}{\mathcal N}
\newcommand{\RR}{\mathcal R}
\newcommand{\LL}{\mathcal L}
\newcommand{\QQ}{\mathcal Q}
\newcommand{\KK}{\mathcal K}
\newcommand{\hv}{\mathbf{h}}
\newcommand{\diff}{\,\mathrm d}
\newcommand{\divg}{\operatorname{div}}
\newcommand{\pp}{\partial}
\newcommand{\step}[1]{\par\smallskip\noindent\textit{#1.}\enspace}
\newcommand{\doititle}[2]{\href{https://doi.org/#1}{#2}}

\begin{document}
\thispagestyle{plain}
\begin{center}
{\LARGE\bfseries A proof of the slow-dispersal conjecture\\[4pt]
 for three competing species\par}
\medskip
\begin{tabular}{@{}c@{\hspace{3em}}c@{}}
  \large Yingchun Qi & \large Yantao Wang \\[2pt]
  \small\href{mailto:qiyingchun@fyust.edu.cn}{\nolinkurl{qiyingchun@fyust.edu.cn}} &
  \small\href{mailto:ytwang4231@gmail.com}{\nolinkurl{ytwang4231@gmail.com}}
\end{tabular}
\end{center}
\medskip

\begin{abstract}
\noindent
In 1998, Dockery, Hutson, Mischaikow, and Pernarowski conjectured that,
among finitely many competing species differing only in their diffusion
rates, the slowest disperser ultimately excludes all others in a
spatially heterogeneous, time-independent environment. We prove this
conjecture for three initially present species with arbitrary distinct
positive diffusion rates, allowing nonconstant H\"older continuous
resource distributions with nonnegative spatial mean, including those
that change sign. To rule out nonempty compact invariant sets in the
interior of the positive cone, we construct an augmented energy
functional coupling the population densities to a nondiffusive scalar
relaxation variable driven by the fastest disperser.
\end{abstract}
\medskip
\noindent\textit{Mathematics Subject Classification (2020).}
35K57, 35B40, 35K51, 92D25.\par
\noindent\textit{Keywords.} Evolution of dispersal, competitive exclusion,
heterogeneous environment, reaction--diffusion system, Lyapunov functional.

\section{Introduction}\label{sec:intro}

The effect of dispersal on the outcome of competition is a classical
problem in spatial ecology. In a spatially heterogeneous but temporally
constant environment, Hastings \cite{Hastings} showed that, when two
populations differ only in their dispersal rates, the slower disperser
can invade the faster one at equilibrium. A natural question is whether
this local invasion advantage leads to global competitive exclusion.
Dockery, Hutson, Mischaikow, and Pernarowski \cite{DHMP} answered this
question affirmatively for two species and conjectured that, among any
finite number of species, the slowest disperser ultimately excludes
all others. In this paper, we prove their conjecture for three species
with arbitrary distinct diffusion rates.

To formulate the conjecture precisely, let $\Omega\subset\R^n$,
$n\ge1$, be a bounded domain with smooth boundary. Consider $N\ge2$
competing species that differ only in their diffusion rates. Their
population densities $u_i=u_i(x,t)$ satisfy the Lotka--Volterra
competition--diffusion system
\begin{equation}\label{eq:model}
 \begin{cases}
 \displaystyle\pp_t u_i=d_i\Delta u_i+
 u_i\left(m(x)-\sum_{j=1}^N u_j\right)
     &\text{in }\Omega\times(0,\infty),\\[4pt]
 \pp_\nu u_i=0&\text{on }\pp\Omega\times(0,\infty),\\
 u_i(\cdot,0)=u_i^0&\text{on }\Om,
 \end{cases}
 \qquad i=1,\ldots,N.
\end{equation}
Here $d_i$ is the diffusion rate of species $i$, $m(x)$ denotes the
local intrinsic growth rate, and $\nu$ is the outward unit normal to
$\pp\Omega$. We assume throughout that
\begin{equation}\label{eq:rates}
 0<d_1<d_2<\cdots<d_N.
\end{equation}
We also assume that, for some $\sigma\in(0,1)$,
\begin{equation}\label{eq:resource}
 m\in C^\sigma(\Om),\qquad m\text{ is nonconstant},\qquad
 \int_\Omega m(x)\diff x\ge0.
\end{equation}
In particular, $m$ may change sign and may have zero spatial mean.

Under \eqref{eq:resource}, for each $d>0$, the scalar logistic problem
\begin{equation}\label{eq:logistic}
 \begin{cases}
 d\Delta\theta+\theta(m(x)-\theta)=0&\text{in }\Omega,\\
 \pp_\nu\theta=0&\text{on }\pp\Omega
 \end{cases}
\end{equation}
admits a unique positive solution, denoted by $\theta_d$
(see Section~\ref{sec:boundarydynamics}).

In the formulation of Cantrell and Lam \cite{CL}, the slow-dispersal
conjecture of Dockery et al.\ \cite{DHMP} reads as follows.

\begin{conjecture}\label{conj:slow}
Let $N\ge2$ and assume \eqref{eq:rates} and \eqref{eq:resource}. If
\begin{equation}\label{eq:data}
 u_i^0\in C(\Om),\qquad u_i^0\ge0,\qquad u_i^0\not\equiv0,
 \qquad i=1,\ldots,N,
\end{equation}
then the solution of \eqref{eq:model} satisfies
\begin{equation}\label{eq:limit}
 u_1(\cdot,t)\longrightarrow\theta_{d_1},\qquad
 u_i(\cdot,t)\longrightarrow0\quad (i=2,\ldots,N),
\end{equation}
uniformly on $\Om$ as $t\to\infty$.
\end{conjecture}

Several basic features of the dynamics are already known for arbitrary
$N$. Dockery et al.\ \cite{DHMP} showed that the only nonnegative
equilibria of \eqref{eq:model} are the zero equilibrium and the $N$
single-species equilibria. Moreover, if a solution with all species
initially present converges to an equilibrium, then its limit must be
$(\theta_{d_1},0,\ldots,0)$. The main difficulty is therefore to
establish convergence to an equilibrium. For two species, this follows
from the theory of monotone dynamical systems, which exploits the
competitive order structure of the system. This order structure is
lost when $N\ge3$.

Progress beyond the two-species case has been made under additional
restrictions on the diffusion rates.
Cantrell and Lam \cite{CL} established the conjecture when the diffusion rates
are sufficiently close to either of two prescribed positive values.
Their proof relies on the persistence of a Morse decomposition under
perturbations of the diffusion rates. Lam and Lou \cite{LL} proved
the conjecture when all diffusion rates are sufficiently large, under
the additional assumption that $\int_\Omega m(x)\diff x>0$. Both
results allow arbitrarily many species and make essential use of
principal Floquet bundles to compare the growth of populations in
the time-dependent environment generated by competition.

For arbitrary distinct positive diffusion rates, the conjecture has
remained open even for three species, despite a complete understanding
of the one- and two-species dynamics. Our main result settles this case.
\nopagebreak
\begin{theorem}\label{thm:main}
Conjecture~\ref{conj:slow} holds for $N=3$.
\end{theorem}

\medskip
\noindent\textbf{Proof strategy and main ideas.}
Suppose that a solution with all three species initially present
fails to converge to $(\theta_{d_1},0,0)$. By analyzing the boundary
dynamics and establishing uniform persistence of the slowest disperser,
we show that the $\omega$-limit set of this solution lies entirely
in the interior of the positive cone. Since this set is nonempty,
compact, and invariant, we can work along a trajectory on which all
three population densities are uniformly bounded above and away from
zero. The key is then to construct a locally
absolutely continuous energy functional $\LL(t)$ that is bounded from
below and satisfies $\LL'(t)\leq-c_*<0$ for almost every $t>0$, with
$c_*$ independent of time.

We begin by considering weighted energy functionals of the form
$\int_\Omega\psi^s\Phi\diff x$, where $\psi$ is a positive, nonconstant
reference profile and $\Phi$ is a potential depending on the normalized
densities $v_i=u_i/\psi$. In the two-species case, a suitable choice
of $\psi$ yields the strictly decreasing energy
\[
 \LL_{12}(t)=\int_\Omega\psi^s
 \left(-\log\bar v_1+\bar v_1+v_2\right)\diff x,
 \qquad \bar v_1=\min\{v_1,1\},
\]
where $s=1+d_1/d_2$. This choice of $s$ eliminates the mixed gradient
term involving $\nabla v_2$ and $\nabla\log\psi$. For three species,
however, no single exponent can eliminate the corresponding terms for
both $v_2$ and $v_3$. Simply adding $v_3$ to the integrand
leaves no positive $|\nabla v_3|^2$ term to control the remaining
mixed term. A natural remedy is to replace the linear term $v_3$ by
$v_3^{1+\tau}/(1+\tau)$, with $\tau>0$, to generate the missing
gradient dissipation. If the remaining part of the potential is of
the form $-\log v_1+\varphi(v_1+v_2)$, however, nonnegative reaction
dissipation forces $\varphi$ to be strictly concave on $(0,1)$,
whereas gradient dissipation requires convexity. To resolve this
conflict, one might allow $\varphi$ to depend also on $v_3$. This
introduces a mixed gradient term involving $\nabla v_2\cdot\nabla v_3$
that is difficult to control when $d_3/d_2$ is large.

Our key idea is to retain the coupling needed for reaction dissipation
while avoiding direct gradient coupling between the fastest disperser
and the other two species. To this end, we introduce a scalar auxiliary
variable $p=p(x,t)$ that tracks $v_3$ through the pointwise relaxation
equation
\[
 \pp_t p=\psi\kappa(p)(v_3-p),\qquad p(\cdot,0)=1,
\]
where $\kappa$ is a positive function to be chosen. We incorporate
this auxiliary variable into the potential by setting
\[
 \Phi(v_1,v_2,v_3,p)=\widetilde\Phi(v_1,v_2,p)
 +\frac{v_3^{1+\tau}}{1+\tau},\qquad \tau>0.
\]
Since $p$ evolves without spatial diffusion, no direct products of
$\nabla v_3$ with $\nabla v_1$ or $\nabla v_2$ arise. The remaining difficulty is to control the
resulting gradient loss involving $|\nabla p|^2$.

To compensate for this loss, we exploit the damping inherent in the
relaxation equation. Setting $Y=\int_1^p\kappa(\zeta)^{-1}\diff\zeta$,
we obtain $\pp_tY=u_3-\psi p$, and hence
\[
 \pp_t\nabla Y+\psi\kappa(p)\nabla Y=\nabla u_3-p\nabla\psi.
\]
Since $\nabla p=\kappa(p)\nabla Y$, the damping term suggests adding
a suitably weighted multiple of $|\nabla Y|^2$ to the energy. More
generally, we introduce the augmented energy functional
\[
 \LL(t)=\int_\Omega\psi^s\Phi\diff x
 +d_1\int_\Omega\psi^{s-1}G(p,\nabla Y,\nabla\log\psi)\diff x,
\]
where $G$ is a quadratic form in its last two arguments with
coefficients depending on $p$. We choose the coefficients so that
the damping compensates for the gradient loss involving $|\nabla p|^2$.
We combine the terms involving
$\nabla u_3$ with the diffusion dissipation of the fastest disperser.
Completing the square then reduces the remaining spatial dissipation
to a quadratic form in $\nabla\log p$ and $\nabla\log\psi$.

By choosing the potential, the gradient correction, and the relaxation
rate jointly, we ensure that the reaction--relaxation dissipation is
nonnegative and that the reduced quadratic form is coercive in the
$\nabla\log\psi$ direction. This yields, for arbitrary $0<d_1<d_2<d_3$,
\begingroup
\postdisplaypenalty=10000
\[
 -\frac{\diff}{\diff t}\LL(t)
 \geq c_0\int_\Omega\psi^s|\nabla\log\psi|^2\diff x>0
\]
\endgroup
for almost every $t>0$, where $c_0>0$ is independent of time. The
spatial heterogeneity of $m$ ensures that $\psi$ is nonconstant.
Integrating this inequality in time contradicts the lower bound on
$\LL$.

\medskip
\noindent\textbf{Organization of the paper.}
In Section~\ref{sec:boundary}, we reduce the global convergence problem
to ruling out nonempty compact invariant sets in the interior of the
positive cone. Section~\ref{sec:energy} introduces the augmented
energy functional and establishes a dissipation criterion.
Section~\ref{sec:coercivity} proves coercivity estimates for the
reduced quadratic form. In Section~\ref{sec:construction}, we construct
the potential, estimate the gradient cost, and derive a criterion for
nonnegative reaction--relaxation dissipation. Finally, in
Section~\ref{sec:rates-proof}, we choose the
relaxation rates, verify the dissipation criterion, and complete the
proof of Theorem~\ref{thm:main}.

\section{Reduction to interior dynamics}\label{sec:boundary}

Throughout the remainder of the paper, we assume that $N=3$ and that
\eqref{eq:rates} and \eqref{eq:resource} hold. We show that if the slowest disperser
is initially present and the $\omega$-limit set meets the boundary of
the positive cone, then the solution converges to the single-species
equilibrium of the slowest disperser.

We work in the Banach space $\mathcal X=C(\Om)^3$, equipped with the
norm $\|u\|_{\mathcal X}=\max_{1\leq i\leq3}\|u_i\|_\infty$.
Let $\mathcal X_+$ denote its nonnegative cone and $\mathcal X_{++}$
the interior of $\mathcal X_+$. Denote the extinction equilibrium and
the single-species equilibria of \eqref{eq:model} by
\[
 E_0=0,\qquad E_j=\theta_{d_j}e_j,\quad j=1,2,3,
\]
where $e_j$ denotes the $j$th coordinate vector in $\R^3$.

Standard parabolic theory, together with the maximum principle and
comparison with the scalar logistic equation $y'=y(\|m\|_\infty-y)$,
yields a unique global nonnegative solution of \eqref{eq:model} for
each initial datum in $\mathcal X_+$. Each such solution is uniformly
bounded in time (see also \cite[Lemma~2.3]{DHMP}).

Let $(T_t)_{t\geq0}$ denote the resulting semiflow on $\mathcal X_+$.
A set $\KK\subset\mathcal X_+$ is called invariant if $T_t\KK=\KK$
for every $t>0$. For $u\in\mathcal X_+$, let $\omega(u)$ denote the
$\omega$-limit set of its forward orbit. By parabolic
regularity~\cite{Lunardi}, $T_t$ maps bounded subsets of $\mathcal X_+$
into relatively compact subsets of $\mathcal X$ for every $t>0$.
In particular, every forward orbit is precompact in $\mathcal X$.
Consequently, $\omega(u)$ is nonempty, compact, and
invariant~\cite{Henry}. We establish the following dichotomy.

\begin{proposition}\label{prop:boundary}
For every $u\in\mathcal X_+$ with $u_1\not\equiv0$, either
\[
 \omega(u)=\{E_1\}\qquad\text{or}\qquad
 \omega(u)\subset\mathcal X_{++}.
\]
\end{proposition}

Proposition~\ref{prop:boundary} reduces the proof of
Theorem~\ref{thm:main} to ruling out nonempty compact invariant sets
in $\mathcal X_{++}$. Its proof combines the boundary dynamics
of Lemma~\ref{lem:boundary-facts} with the uniform persistence of the
slowest disperser established in Lemma~\ref{lem:persistence}.

\subsection{Boundary dynamics and invasion inequalities}\label{sec:boundarydynamics}

For $d>0$ and $q\in C(\Om)$, let $\Lambda_1(d,q)$ denote the principal
Neumann eigenvalue of $d\Delta+q$. It is simple, admits an eigenfunction
that is strictly positive on $\Om$, and has the variational characterization
\begin{equation}\label{eq:rayleigh}
 \Lambda_1(d,q)
 =\sup_{0\ne\phi\in H^1(\Omega)}
 \frac{\int_\Omega\big(q\phi^2-d|\nabla\phi|^2\big)\diff x}
      {\int_\Omega\phi^2\diff x}.
\end{equation}
Under \eqref{eq:resource}, we have $\Lambda_1(d,m)>0$ for every $d>0$.
Indeed, the constant test function $\phi\equiv1$ gives a nonnegative
Rayleigh quotient, and equality with $\Lambda_1(d,m)$ would force $m$
to be constant.

To treat both the single-species subsystems and the reference profile
in Section~\ref{sec:profile}, we consider, for $d>0$ and $\zeta>0$,
the scalar equation
\begin{equation}\label{eq:scalar}
 \pp_t v=d\Delta v+v(m-v^\zeta)\quad\text{in }\Omega\times(0,\infty),
 \qquad \pp_\nu v=0\quad\text{on }\pp\Omega\times(0,\infty).
\end{equation}
Since $\Lambda_1(d,m)>0$, a sufficiently small positive multiple of
the positive principal eigenfunction of $d\Delta+m$ is a subsolution,
while sufficiently large constants are supersolutions. The method of
sub- and supersolutions thus gives a positive equilibrium $V$
(see \cite[Chapter~3]{CC}). It is nonconstant by \eqref{eq:resource}
and belongs to $C^{2+\sigma}(\Om)$ by elliptic regularity.

To prove global attraction, let $a(t)$ solve $a'=ca(1-a^\zeta)$,
where $c=\min_{\Om}V^\zeta>0$.
Then $a(t)V$ is a subsolution if $0<a(0)<1$ and a supersolution
if $a(0)>1$. For any nontrivial nonnegative solution $v$, the strong maximum
principle and the Hopf boundary lemma give $v(\cdot,1)>0$ on $\Om$. Thus we can bound $v(\cdot,t+1)$ for $t\ge0$
between two such multiples of $V$ by choosing their initial values
appropriately. Since both multipliers tend to one, comparison
gives uniform convergence to $V$ and hence uniqueness of the positive
equilibrium. In particular, for $\zeta=1$, the positive equilibrium
is the solution $\theta_d$ of \eqref{eq:logistic}.

Returning to \eqref{eq:model}, write $\Sigma(u)=u_1+u_2+u_3$.
If $U$ is a nonnegative equilibrium with $U_i\equiv0$, the invasion
rate of species~$i$ at $U$ is the principal eigenvalue
$\Lambda_1(d_i,m-\Sigma(U))$ of the corresponding linearized operator.

\begin{lemma}[Boundary dynamics and invasion inequalities]\label{lem:boundary-facts}
\begin{enumerate}
\item\label{item:boundary-convergence}
Let $u\in\mathcal X_+\setminus\{0\}$ have at least one component
identically zero. Then
\[
 T_tu\longrightarrow E_k\quad\text{in }\mathcal X
 \quad\text{as }t\to\infty,
 \qquad k=\min\{i:u_i\not\equiv0\}.
\]
\item\label{item:positive-invasion}
Every species has a positive invasion rate at $E_0$. At $E_j$, the
invasion rate of species~$i\ne j$ is positive if $i<j$ and negative
if $i>j$.
\item\label{item:local-stability}
The equilibrium $E_1$ is locally asymptotically stable in $\mathcal X_+$.
\end{enumerate}
\end{lemma}
\begin{proof}
\ref{item:boundary-convergence}\enspace If only one species is initially
present, the assertion follows from the convergence result for
\eqref{eq:scalar} with $\zeta=1$. If two species are initially present,
their densities are strictly positive on $\Om$ for every $t>0$.
Relabeling these species in increasing order of their diffusion rates
and applying the theorem of Dockery et al.~\cite{DHMP} in the form
stated by Cantrell and Lam~\cite[Theorem~1.1]{CL}, we obtain the
desired convergence. This formulation also covers the case
$\int_\Omega m\diff x=0$.

\ref{item:positive-invasion}\enspace At $E_0$, each species~$i$ has
invasion rate $\Lambda_1(d_i,m)>0$. At $E_j$, the invasion rate of
species~$i\ne j$ is $\Lambda_1(d_i,q_j)$, where $q_j=m-\theta_{d_j}$.
Since $\theta_{d_j}$ is a positive eigenfunction of $d_j\Delta+q_j$
with eigenvalue zero, we have $\Lambda_1(d_j,q_j)=0$.

The function $q_j$ is nonconstant. Indeed, if it were constant,
integrating the equation for $\theta_{d_j}$ would give $q_j=0$.
The Neumann boundary condition would then imply that $\theta_{d_j}$,
and hence $m$, is constant. Consequently, every principal eigenfunction
of $d\Delta+q_j$ is nonconstant. For $0<d<d'$, testing \eqref{eq:rayleigh}
with a principal eigenfunction associated with $\Lambda_1(d',q_j)$
gives $\Lambda_1(d,q_j)>\Lambda_1(d',q_j)$. Thus we obtain the strict
invasion inequalities~\cite{Hastings,DHMP}
\begin{equation}\label{eq:invasion}
 \Lambda_1(d_i,q_j)>0\quad(i<j),\qquad
 \Lambda_1(d_i,q_j)<0\quad(i>j).
\end{equation}

\ref{item:local-stability}\enspace The linearization at $E_1$ is block
triangular. Since $\theta_{d_1}>0$, the resident block has principal
eigenvalue
\[
 \Lambda_1(d_1,q_1-\theta_{d_1})<\Lambda_1(d_1,q_1)=0.
\]
The other two diagonal blocks have negative principal eigenvalues
by \eqref{eq:invasion}. Since the off-diagonal blocks are bounded
multiplication operators, the linearized semigroup is exponentially
stable by the variation-of-constants formula. Hence $E_1$ is locally
asymptotically stable in $\mathcal X_+$ by the principle of
linearized stability~\cite{Henry}.
\end{proof}

\subsection{Uniform persistence and proof of Proposition~\ref{prop:boundary}}\label{sec:persistence}

Consider the forward invariant boundary face
\[
 \mathcal F_1=\{u\in\mathcal X_+:u_1\equiv0\},
\]
where species~$1$ is absent. By
Lemma~\ref{lem:boundary-facts}\ref{item:boundary-convergence}--\ref{item:positive-invasion},
every orbit in $\mathcal F_1$ converges to an equilibrium at which
species~$1$ has a positive invasion rate.

We use this property to establish the uniform persistence of species~$1$.
For the general theory, see~\cite{Zhao,ST}. Our self-contained proof is
based on the total mass
\[
 P(u)=\int_\Omega u_1\diff x.
\]

\begin{lemma}[Uniform persistence of the slowest disperser]\label{lem:persistence}
There exists $\eta>0$ such that
\[
 \liminf_{t\to\infty}P(T_tu)\ge\eta
 \qquad\text{for all }u\in\mathcal X_+\setminus\mathcal F_1.
\]
\end{lemma}
\begin{proof}
\textit{Step 1. A compact absorbing set and a mass estimate.}\enspace
Fix $R_0>\|m\|_\infty$. The logistic comparison used above shows that
the set $\mathcal B=\{u\in\mathcal X_+:\|u\|_{\mathcal X}\le R_0\}$
is forward invariant and absorbs every orbit. By parabolic
regularity~\cite{Lunardi}, $\mathcal B_1=\overline{T_1\mathcal B}$ is
a compact subset of $\mathcal B$. Continuity and the semiflow property
ensure that $\mathcal B_1$ is also forward invariant and absorbing.

For every $v\in\mathcal B_1$, we have $m-\Sigma(v)\ge-\gamma_0$,
where $\gamma_0=3R_0+\|m\|_\infty$. Integrating the first equation
in \eqref{eq:model} over $\Omega$ and applying Gronwall's inequality,
we obtain
\begin{equation}\label{eq:mass-lower}
 P(T_tu)\ge e^{-\gamma_0 t}P(u),
 \qquad u\in\mathcal B_1,\quad t\ge0.
\end{equation}

\step{Step 2. A uniform doubling estimate}
We claim that there exist $\varepsilon,T_0>0$ such that
\begin{equation}\label{eq:doubling}
 u\in\mathcal B_1,\quad P(u)\le\varepsilon
 \quad\Longrightarrow\quad
 P(T_tu)\ge2P(u)\quad\text{for some }t\in(0,T_0].
\end{equation}

We first establish a doubling estimate in a neighborhood of each point
of $\mathcal B_1\cap\mathcal F_1$. Fix such a point $u^*$. As observed
above, $T_tu^*\to E$ for some $E\in\{E_0,E_2,E_3\}$, and the invasion
rate $\Lambda_E:=\Lambda_1(d_1,m-\Sigma(E))$ is positive.
Let $\varphi$ be the associated positive principal eigenfunction,
normalized by $\max_{\Om}\varphi=1$, and set
$c_\varphi=\min_{\Om}\varphi>0$.

Choose $t_0>0$ such that $\|\Sigma(T_tu^*)-\Sigma(E)\|_\infty<\Lambda_E/4$
for all $t\ge t_0$. Choose $t_1>t_0$ sufficiently large that
\[
 c_\varphi e^{\Lambda_E(t_1-t_0)/2-\gamma_0t_0}\ge2.
\]
By continuous dependence on the initial data, there exists
a neighborhood $U$ of $u^*$ in $\mathcal B_1$
such that, for every $u\in U$, the solution $\tilde u(t)=T_tu$ satisfies
\[
 \|\Sigma(\tilde u(t))-\Sigma(E)\|_\infty<\frac{\Lambda_E}{2}
 \qquad(t_0\le t\le t_1).
\]

Testing the first equation in \eqref{eq:model} against $\varphi$ on
this interval gives
\[
\begin{aligned}
 \frac{\diff}{\diff t}\int_\Omega \tilde u_1\varphi\diff x
 &=\int_\Omega\bigl(\Lambda_E+\Sigma(E)-\Sigma(\tilde u)\bigr)
  \tilde u_1\varphi\diff x\\
 &\ge\frac{\Lambda_E}{2}\int_\Omega \tilde u_1\varphi\diff x.
\end{aligned}
\]
Integrating over $[t_0,t_1]$ and using $c_\varphi\le\varphi\le1$
together with \eqref{eq:mass-lower}, we obtain
\[
 P(T_{t_1}u)\ge c_\varphi e^{\Lambda_E(t_1-t_0)/2}P(T_{t_0}u)
 \ge c_\varphi e^{\Lambda_E(t_1-t_0)/2-\gamma_0 t_0}P(u)
 \ge2P(u).
\]

By compactness, $\mathcal B_1\cap\mathcal F_1$ is covered by finitely
many such neighborhoods. Since $P$ is continuous on the compact set
$\mathcal B_1$ and vanishes precisely on $\mathcal F_1$, their union
contains $\{u\in\mathcal B_1:P(u)\le\varepsilon\}$ for some
$\varepsilon>0$. Taking $T_0$ to be the largest of the corresponding
doubling times proves \eqref{eq:doubling}.

\step{Step 3. Uniform persistence}
Fix $u\in\mathcal X_+\setminus\mathcal F_1$. Since $\mathcal B_1$
absorbs every orbit and $P(T_tu)>0$ for all $t>0$ by the strong
maximum principle, we may assume, after a time shift, that
$u\in\mathcal B_1$ and $P(u)>0$. Finitely many applications of
\eqref{eq:doubling} then yield $P(T_{t_*}u)>\varepsilon$ for some
$t_*\ge0$.

For any $t>t_*$ with $P(T_tu)<\varepsilon$, let $t'\in(t_*,t)$ be
the last time at which $P(T_{t'}u)=\varepsilon$. By
\eqref{eq:doubling}, the mass reaches at least $2\varepsilon$ at
some time in $(t',t'+T_0]$. Since it remains below $\varepsilon$
on $(t',t]$, we must have $t-t'<T_0$. Hence \eqref{eq:mass-lower} gives
\[
 P(T_tu)\ge e^{-\gamma_0(t-t')}P(T_{t'}u)\ge\varepsilon e^{-\gamma_0 T_0}.
\]
Consequently, $P(T_tu)\ge\eta:=\varepsilon e^{-\gamma_0 T_0}$ for all
$t\ge t_*$, where $\eta$ is independent of $u$.
\end{proof}

\begin{proof}[Proof of Proposition~\ref{prop:boundary}]
Fix $u\in\mathcal X_+$ with $u_1\not\equiv0$ and suppose that
$\omega(u)$ meets $\pp\mathcal X_+$. Choose
$\hat u\in\omega(u)\cap\pp\mathcal X_+$. By Lemma~\ref{lem:persistence}
and the continuity of $P$, we have $P(\hat u)\ge\eta>0$, so
$\hat u_1\not\equiv0$.

By the invariance of $\omega(u)$, we have $\hat u=T_1\tilde u$ for
some $\tilde u\in\omega(u)$. The strong maximum principle and the Hopf
boundary lemma imply that each component of $\hat u$ is either
identically zero or strictly positive on $\Om$. Since
$\hat u\in\pp\mathcal X_+$ and $\hat u_1\not\equiv0$, at least one of
the other two components vanishes identically. It follows from
Lemma~\ref{lem:boundary-facts}\ref{item:boundary-convergence}
that $T_t\hat u\to E_1$.

Since $\omega(u)$ is closed and invariant, $E_1\in\omega(u)$. By
Lemma~\ref{lem:boundary-facts}\ref{item:local-stability}, the basin of
attraction of $E_1$ contains a neighborhood of $E_1$. The orbit
through $u$ therefore enters this neighborhood, and hence
$T_tu\to E_1$. Thus $\omega(u)=\{E_1\}$.
\end{proof}

\section{The augmented energy and a dissipation criterion}\label{sec:energy}

By Proposition~\ref{prop:boundary}, it suffices to exclude nonempty
compact invariant sets in $\mathcal X_{++}$. Suppose that such a set
$\KK$ exists and fix a forward orbit $u(\cdot,t)$ in $\KK$. Our goal
is to construct an augmented energy functional along this orbit and
establish a criterion for strict dissipation
(Proposition~\ref{prop:criterion}).

Compactness of $\KK$ in $\mathcal X_{++}$ ensures that all three
densities are uniformly bounded above and away from zero.
In particular, the reaction terms in \eqref{eq:model} are uniformly
bounded. Parabolic $L^q$ estimates and Sobolev embedding, followed
by boundary Schauder estimates, yield uniform
$C^{2+\sigma',1+\sigma'/2}$ bounds on $\Om\times[1/2,1]$
for solutions with initial data in $\KK$, for every
$0<\sigma'<\sigma$ (see~\cite{Lunardi}).
Since $\KK=T_1\KK$, the functions $u_i(\cdot,t)$ and
$\pp_t u_i(\cdot,t)$ are uniformly bounded in $C^{2+\sigma'}(\Om)$
and $C(\Om)$, respectively, for all $t\ge0$. The same argument gives
joint continuity of $u_i$ and $\nabla u_i$ on $\Om\times[0,\infty)$.

The augmented energy we seek has the form
\[
 \LL(t)=\int_\Omega\psi^s\Phi(v_1,v_2,v_3,p)\diff x
       +d\int_\Omega\psi^{s-1}G\diff x,
 \qquad v_i=\frac{u_i}{\psi},\quad d=d_1.
\]
Sections~\ref{sec:profile}--\ref{sec:relaxation} introduce the
normalization and the auxiliary relaxation variable $p$. In
Sections~\ref{sec:potential}--\ref{sec:gradient-estimates}, we construct
the truncated potential $\Phi$ and identify the gradient loss that
motivates the correction $G$. We complete the energy construction and
derive the dissipation identity in Section~\ref{sec:correction}, before
establishing the dissipation criterion in Section~\ref{sec:criterion}.
Table~\ref{tab:notation} summarizes the notation.

\subsection{Normalization and the two-species case}\label{sec:profile}

We choose the reference profile $\psi$ and the weight exponent $s$
to facilitate the construction of a dissipative energy for the two
slower dispersers. We then identify the obstruction to extending this
construction to three species.

\step{The normalized equations}
For the moment, let $\psi\in C^2(\Om)$ be any positive function
satisfying $\pp_\nu\psi=0$ on $\pp\Omega$. Set
\[
 w=v_1+v_2,\quad \NN=w+v_3-1,\qquad
 \hv=\nabla\log\psi,\quad R_\psi=m-\psi+d\frac{\Delta\psi}{\psi}.
\]
Writing $d_i=d+(d_i-d)$ and substituting $u_i=\psi v_i$ into
\eqref{eq:model}, we obtain
\[
 \pp_t v_i=d\psi^{-2}\divg(\psi^2\nabla v_i)
 +(d_i-d)\psi^{-1}\Delta(\psi v_i)+(R_\psi-\psi\NN)v_i,
 \qquad i=1,2,3.
\]
Both $v_i$ and $\psi v_i$ satisfy homogeneous Neumann boundary
conditions. The first diffusion operator is common to all three
species, while the second vanishes for the slowest disperser.

\step{Choice of the weight}
We start with the base potential $\Phi_{\rm base}=-\log v_1+w+v_3$.
Since $\sum_{i=1}^3 v_i\pp_{v_i}\Phi_{\rm base}=\NN$, the competition
term contributes a nonnegative square to the dissipation. More precisely,
\[
 -\frac{\diff}{\diff t}\int_\Omega\psi^s\Phi_{\rm base}\diff x
 =\int_\Omega\psi^{s+1}\NN^2\diff x
  +\int_\Omega\psi^s\sum_{i=1}^3\mathcal D_i\diff x,
\]
where $\mathcal D_i$ denotes the contribution of the diffusion and
$R_\psi$ terms for species~$i$.

Since $\Phi_{\rm base}$ is linear in $v_2$ and $v_3$, integration by
parts gives, for $i=2,3$,
\[
 \mathcal D_i
 =\big[d_i(s-1)-d\big]\hv\cdot\nabla v_i
  +v_i\big[(d_i-d)(s-1)|\hv|^2-R_\psi\big].
\]
The coefficient of the mixed term is $d(s-2)+(d_i-d)(s-1)=d_i(s-1)-d$,
with the two contributions arising from the two diffusion operators.
The linear dependence on $v_i$ leaves no $|\nabla v_i|^2$ term to
control this mixed term.

Since $d_2\ne d_3$, no single exponent $s$ eliminates both mixed terms.
Guided by the two-species case, we eliminate the mixed term for
species~$2$ by imposing $d_2(s-1)=d$. We thus set
\begin{equation}\label{eq:parameters}
 d=d_1,\quad \alpha=\frac{d_1}{d_2}\in(0,1),\quad
 \beta=\frac{d_3}{d_2}>1,\quad s=1+\alpha,\quad
 A=1-\alpha,\quad D=\frac{A^2}{4}.
\end{equation}
For a general potential $\Phi$, this choice still eliminates the term
proportional to $(\pp_{v_2}\Phi)\hv\cdot\nabla v_2$, since
$d(s-2)+(d_2-d)(s-1)=0$.

\step{Choice of the reference profile}
We now examine how the choice of $\psi$ affects the diffusion
contributions of the two slower dispersers. Set
$b=-v_1\pp_{v_1}\Phi_{\rm base}=1-v_1$. Using $s-2=-A$ and completing
the square in $\nabla\log v_1$, we obtain
\[
 \begin{aligned}
 \mathcal D_1
 &=d|\nabla\log v_1|^2+dAb\,\nabla\log v_1\cdot\hv+bR_\psi\\
 &=d\left|\nabla\log v_1+\frac A2 b\hv\right|^2
   +b\big(R_\psi-dDb|\hv|^2\big),\\
 \mathcal D_2&=v_2\big(dA|\hv|^2-R_\psi\big).
 \end{aligned}
\]

The natural choice $\psi=\theta_d$ gives $R_\psi=0$, leaving the
negative term $-dDb^2|\hv|^2$ in $\mathcal D_1$. We first seek a
choice of $R_\psi$ that makes both $\mathcal D_1$ and $\mathcal D_2$
nonnegative whenever $0<v_1\le1$. Since $0\le b<1$ in this range,
it suffices to require
\[
 dD|\hv|^2\le R_\psi\le dA|\hv|^2.
\]
As $0<D<A$, we may choose the lower endpoint, which retains the
largest coefficient of $v_2|\hv|^2$ in $\mathcal D_2$. We thus require
\begin{equation}\label{eq:profile}
 m-\psi+d\frac{\Delta\psi}{\psi}=dD|\nabla\log\psi|^2.
\end{equation}

With this choice, the remainder outside the square in $\mathcal D_1$
is $dDv_1(1-v_1)|\hv|^2$, while $\mathcal D_2=d(A-D)v_2|\hv|^2\ge0$.
The change of sign of $v_1(1-v_1)$ at $v_1=1$ motivates a truncation
of the potential in $v_1$.

To solve \eqref{eq:profile} subject to $\pp_\nu\psi=0$, set
$\ell=1-D\in(3/4,1)$. The substitution $V=\psi^\ell$ yields
\[
 \frac d\ell\Delta V+V(m-V^{1/\ell})=0\quad\text{in }\Omega,
 \qquad \pp_\nu V=0\quad\text{on }\pp\Omega.
\]
By the result for \eqref{eq:scalar} in Section~\ref{sec:boundarydynamics},
with diffusivity $d/\ell$ and exponent $1/\ell$, this problem admits
a unique positive solution $V\in C^{2+\sigma}(\Om)$.
Hence \eqref{eq:profile}, subject to $\pp_\nu\psi=0$, admits a unique
positive solution $\psi=V^{1/\ell}\in C^{2+\sigma}(\Om)$, which is
nonconstant. With this choice of $\psi$, the normalized system becomes
\begin{equation}\label{eq:ratios}
 \pp_t v_i
 =d\psi^{-2}\divg(\psi^2\nabla v_i)
  +(d_i-d)\psi^{-1}\Delta(\psi v_i)
  +\big(dD|\hv|^2-\psi\NN\big)v_i,
 \qquad i=1,2,3.
\end{equation}

\begin{remark}[Strict dissipation in the two-species case]\label{rem:benchmark}
We briefly consider the two-species subsystem obtained by setting
$u_3\equiv0$. Suppose that $u_1$ and $u_2$ are both initially present,
so that their densities are strictly positive on $\Om$ for every $t>0$.

To remove the negative contribution of $v_1(1-v_1)$ for $v_1>1$, set
$\bar v_1=\min\{v_1,1\}$ and $\bar w=\bar v_1+v_2$. For $t>0$, consider
the truncated energy
\[
 \LL_{12}(t)=\int_\Omega\psi^s(-\log\bar v_1+\bar w)\diff x.
\]

The derivative of $-\log\bar v_1+\bar v_1$ with respect to $v_1$ is
$1-1/\bar v_1$, which is locally Lipschitz on $(0,\infty)$ and
vanishes for $v_1\ge1$. The Sobolev chain rule and Stampacchia's
lemma~\cite[Theorem~4.4(iv)]{EG} give
\[
 \nabla\bar v_1=\mathbf{1}_{\{v_1<1\}}\nabla v_1
 \qquad\text{a.e. in }\Omega.
\]
Writing $\bar b=1-\bar v_1$ and repeating the preceding calculation,
we obtain
\[
 \begin{aligned}
 -\LL_{12}'(t)
 ={}&\int_\Omega\psi^{s+1}(w-1)(\bar w-1)\diff x\\
 &+d\int_\Omega\psi^s\left[
    \left|\nabla\log\bar v_1+\frac A2\bar b\hv\right|^2
    +D\bar v_1\bar b|\hv|^2+(A-D)v_2|\hv|^2\right]\diff x.
 \end{aligned}
\]

The reaction contribution remains nonnegative after truncation.
Indeed, $\bar w=w$ if $v_1\le1$, while $w>\bar w>1$ if $v_1>1$.
Since $\bar b\ge0$, $A>D$, $v_2>0$, and $\psi$ is nonconstant,
it follows that
\[
 -\LL_{12}'(t)\ge d(A-D)\int_\Omega\psi^s v_2|\nabla\log\psi|^2\diff x>0
 \qquad(t>0).
\]
\end{remark}

For three species, however, truncating $v_1$ leaves the mixed term
$d(\beta-1)\hv\cdot\nabla v_3$ in $\mathcal D_3$ uncontrolled.

\subsection{An auxiliary variable and its relaxation dynamics}\label{sec:relaxation}

\step{Difficulties with direct extensions}
To obtain a positive $|\nabla v_3|^2$ term, we replace $v_3$ in
$\Phi_{\rm base}$ by the strictly convex function $v_3^{1+\tau}/(1+\tau)$,
where, in view of the estimates below, we restrict $\tau$ to
$0<\tau\le\alpha$. This contributes
$\tau d_3\psi^s v_3^{\tau-1}|\nabla v_3|^2$ to the dissipation.
We examine two natural choices for the remaining part of the potential.
\begin{itemize}
\item \emph{Separable potential.} Consider
\[
 \Phi=-\log v_1+\varphi(w)+\frac{v_3^{1+\tau}}{1+\tau},
 \qquad \varphi\in C^2((0,\infty)).
\]
Since the coefficient of $|\nabla v_2|^2$ in the dissipation is
$d_2\psi^s\varphi''(w)$, pointwise nonnegativity of the gradient
dissipation for arbitrary gradients requires
$\varphi''(w)\ge0$. On the other hand, nonnegative reaction dissipation
requires
\[
 (w+v_3-1)\big(w\varphi'(w)+v_3^{1+\tau}-1\big)\ge0
 \qquad(w,v_3>0).
\]
For each $v_3\in(0,1)$, the first factor changes sign at $w=1-v_3$,
so the second must vanish there. Consequently,
\[
 \varphi'(1-v_3)=\frac{1-v_3^{1+\tau}}{1-v_3}
 =(1+\tau)\int_0^1(1-u+uv_3)^\tau\diff u.
\]
Differentiating with respect to $v_3$ gives $\varphi''(1-v_3)<0$,
contradicting the required convexity of $\varphi$.

\item \emph{Direct coupling.} To gain more freedom in satisfying the
reaction sign condition, consider
\[
 \Phi=-\log v_1+f(w,v_3)+\frac{v_3^{1+\tau}}{1+\tau},
\]
where $f$ is smooth. This introduces a mixed term
$\nabla v_2\cdot\nabla v_3$ with coefficient $(d_2+d_3)f_{wv_3}$
after division by $\psi^s$. Setting $\nabla v_1=0$, we see that
nonnegativity of the part quadratic in $\nabla v_2$ and $\nabla v_3$
requires
\[
 \frac{(1+\beta)^2}{4\beta}f_{wv_3}^2
 \le f_{ww}\big(f_{v_3v_3}+\tau v_3^{\tau-1}\big).
\]
Since $(1+\beta)^2/(4\beta)\to\infty$ as $\beta\to\infty$, no fixed
choice of $f$ and $\tau$ with $f_{wv_3}\not\equiv0$ can satisfy this
condition for all $\beta>1$.
\end{itemize}

\step{The auxiliary relaxation variable}
To retain the flexibility of direct coupling without introducing
mixed gradients between the fastest and the two slower dispersers,
we replace $v_3$ in $f(w,v_3)$ by a nondiffusive auxiliary variable
$p$. We thus consider the potential
\[
 \Phi_{\rm raw}=-\log v_1+f(w,p)+\frac{v_3^{1+\tau}}{1+\tau}.
\]

At each spatial point, $p$ tracks $v_3$ through the relaxation equation
\begin{equation}\label{eq:filter}
 \pp_t p=\psi\kappa(p)(v_3-p),\qquad p(\cdot,0)=1,
\end{equation}
where the relaxation rate $\kappa$ is positive, continuous, and
piecewise $C^1$ on $(0,\infty)$, with finitely many breakpoints at
which $\kappa'$ has finite one-sided limits. The factor $\psi$
ensures that competition and relaxation contribute to the dissipation
with the same weight $\psi^{s+1}$.

To see how the auxiliary variable removes the convexity obstruction,
consider $v_3=p$, where the relaxation term vanishes. The same
sign-change argument as above shows that nonnegative reaction
dissipation requires
\[
 f_w(1-p,p)=\frac{1-p^{1+\tau}}{1-p},\qquad 0<p<1.
\]
For each fixed $p\in(0,1)$, this condition prescribes $f_w(\cdot,p)$
at only one point. Differentiating along $w=1-p$, we find
\[
 f_{wp}(1-p,p)-f_{ww}(1-p,p)
 =\frac{\diff}{\diff p}\left(\frac{1-p^{1+\tau}}{1-p}\right)>0.
\]
Thus $f_{ww}$ may remain positive, in which case $f_{wp}>f_{ww}>0$
along this curve (see Section~\ref{sec:multiplier-cost}).

The diffusion of the two slower species now produces mixed gradient
terms involving $\nabla p$, including
\[
 \psi^s f_{wp}(w,p)(d_1\nabla v_1+d_2\nabla v_2)\cdot\nabla p.
\]
Since $p$ has no diffusion, its evolution supplies no corresponding
$|\nabla p|^2$ term.

\step{Gradient damping}
The relaxation dynamics itself provides damping for a suitably
rescaled gradient of $p$. Since $\kappa$ is locally Lipschitz,
\eqref{eq:filter} admits a unique local solution. Comparison with
constants gives
\begin{equation}\label{eq:pcompact}
 0<\min\{1,\inf v_3\}\le p\le\max\{1,\sup v_3\}<\infty,
\end{equation}
where the infimum and supremum are taken over $\Om\times[0,\infty)$.
In particular, the solution exists globally.

To expose the damping without differentiating $\kappa$, we introduce
the change of variables
\[
 Y=\Theta(p):=\int_1^p\frac{\diff\zeta}{\kappa(\zeta)}.
\]
Since $\kappa$ is positive and continuous, $\Theta$ is strictly
increasing and has a $C^1$ inverse on its image, with
$(\Theta^{-1})'=\kappa\circ\Theta^{-1}$. Equation~\eqref{eq:filter}
becomes
\[
 \pp_t Y=u_3-\psi\Theta^{-1}(Y),\qquad Y(\cdot,0)=0.
\]
The right-hand side and its first derivatives with respect to $x$
and $Y$ are jointly continuous. By differentiable dependence of ODE
solutions on parameters, $Y$ is continuously differentiable in
$x\in\Omega$, and its gradient satisfies
\[
 \pp_t\nabla Y+\psi\kappa(p)\nabla Y=\nabla u_3-p\nabla\psi,
 \qquad \nabla Y(\cdot,0)=0.
\]
The variation-of-constants formula shows that $\nabla Y$ extends
continuously to $\Om\times[0,\infty)$. The same holds for
$\nabla p=\kappa(p)\nabla Y$.

By \eqref{eq:pcompact}, the damping coefficient $\psi\kappa(p)$
is uniformly positive, while the forcing term is uniformly bounded
by the regularity estimates established at the beginning of this
section. The same formula therefore gives
\[
 \sup_{t\ge0}\left(\|\nabla Y(\cdot,t)\|_\infty
 +\|\nabla p(\cdot,t)\|_\infty\right)<\infty.
\]

For the coordinatewise gradient estimates below, write
$\pp_j=\pp/\pp x_j$ for $j=1,\ldots,n$ and set
\begin{equation}\label{eq:gradnames}
 h_j=\pp_j\log\psi,\qquad g_j=\psi^{-1}\pp_j u_3=\pp_j v_3+v_3 h_j,
 \qquad Y_j=\pp_j Y=\frac{\pp_j p}{\kappa(p)}.
\end{equation}
The damped gradient equation in direction $j$ then reads
\begin{equation}\label{eq:filtergrad}
 \pp_t Y_j=\psi(g_j-ph_j)-\psi\kappa(p)Y_j.
\end{equation}
Before exploiting the damping in \eqref{eq:filtergrad}, we first
complete the construction of the potential and identify the gradient
terms that the correction must control.

\subsection{Truncation of the potential}\label{sec:potential}

As in Remark~\ref{rem:benchmark}, we truncate $\Phi_{\rm raw}$ in
$v_1$ to control the diffusion contribution of the slowest disperser.
The truncation threshold now depends on $v_2$ and $p$. We show that
if the reaction--relaxation dissipation is nonnegative for all
positive states before truncation, then it remains nonnegative after
truncation.

Throughout the remainder of Section~\ref{sec:energy}, we write $C=f_w$
and assume that
\[
 f,C\in C^1([0,\infty)\times(0,\infty)),
 \qquad C>0,\quad C_w>0.
\]

\step{The need for truncation}
For the untruncated potential, set
\[
 F_1:=\pp_{v_1}\Phi_{\rm raw}=C(w,p)-\frac1{v_1},
 \qquad b:=-v_1F_1=1-v_1C(w,p).
\]
Integrating by parts in \eqref{eq:ratios} and completing the square,
we obtain the contribution of species~$1$ to the spatial dissipation,
divided by $d\psi^s$, in the form
\[
 (\nabla F_1-AF_1\hv)\cdot\nabla v_1-Dv_1F_1|\hv|^2
 =\left|\nabla\log v_1+\frac A2 b\hv\right|^2
  +Db(1-b)|\hv|^2+\nabla C(w,p)\cdot\nabla v_1 .
\]

Since $1-b=v_1C(w,p)>0$, the coefficient $Db(1-b)$ is negative
precisely when $F_1>0$. In a pointwise estimate valid for all positive states, this loss
cannot in general be offset by the contribution of species~$2$. Indeed, when $\nabla v_1=\nabla v_2=\nabla p=0$,
the combined spatial contribution of the two slower dispersers,
divided by $d\psi^s$, is
\[
 \big[D+((A-D)v_2-Dv_1)C(w,p)\big]|\hv|^2.
\]
Since $C(w,p)\ge C(v_2,p)>0$, this expression tends to $-\infty$
as $v_1\to\infty$ for fixed $v_2,p>0$ and $\hv\ne0$.

\step{The truncated potential}
To keep the first multiplier nonpositive, we truncate $\Phi_{\rm raw}$
at its minimum with respect to $v_1$, where $F_1$ changes sign.
For fixed $v_2,p>0$, the truncation threshold $\xi=\xi(v_2,p)$ is the
unique positive solution of
\begin{equation}\label{eq:threshold}
 \xi C(\xi+v_2,p)=1.
\end{equation}
Indeed, the left-hand side increases from zero to infinity, with
derivative $C+\xi C_w>0$. Hence $F_1$ changes sign from negative to
positive at $\xi$, and the implicit function theorem gives
$\xi\in C^1$. Setting $\bar v_1=\min\{v_1,\xi\}$ and
$\bar w=\bar v_1+v_2$, we define
\begin{equation}\label{eq:potential}
 \Phi(v_1,v_2,v_3,p)=\Phi_{\rm raw}(\bar v_1,v_2,v_3,p)
   =-\log\bar v_1+f(\bar w,p)+\frac{v_3^{1+\tau}}{1+\tau}.
\end{equation}

Since $v_1$, $v_2$ and $p$ range over compact subsets of
$(0,\infty)$, so does $\bar v_1$.

Although $\bar v_1$ is generally not differentiable across $v_1=\xi$,
the truncated potential $\Phi$ is $C^1$. Indeed, for $v_1>\xi$, all
terms involving derivatives of $\xi$ vanish by \eqref{eq:threshold},
since they contain the factor $C(\xi+v_2,p)-1/\xi$. Thus the first
derivatives agree across the threshold. Writing $\Phi_i=\pp_{v_i}\Phi$
and $\Phi_p=\pp_p\Phi$, we obtain
\begin{subequations}
\begin{equation}\label{eq:multipliers}
 \Phi_1=C(\bar w,p)-\frac{1}{\bar v_1},\qquad
 \Phi_2=C(\bar w,p),\qquad \Phi_3=v_3^\tau,\qquad \Phi_p=f_p(\bar w,p).
\end{equation}
In particular, $\Phi_1=\min\{F_1,0\}$, and
\[
 0\le -\bar v_1\Phi_1=1-\bar v_1C(\bar w,p)<1,\qquad
 (v_1-\bar v_1)\Phi_1=0.
\]

Since $\xi$ and $C$ are $C^1$, the functions $\bar v_1$ and
$\Phi_i$, $i=1,2,3$, are locally Lipschitz in $(v_1,v_2,v_3,p)$
by \eqref{eq:multipliers}. For each fixed $t$, the function
$v_1-\bar v_1$ belongs to $W^{1,2}(\Omega)$ and vanishes on
$\{v_1\le\xi\}$. Stampacchia's lemma~\cite[Theorem~4.4(iv)]{EG}
therefore gives
$\nabla v_1=\nabla\bar v_1$ almost everywhere on this set. On
$\{v_1>\xi\}$, both $\Phi_1$ and $\nabla\Phi_1$ vanish. Consequently,
almost everywhere in $\Omega$,
\begin{equation}\label{eq:trunc-gradient}
 \Phi_1\pp_j v_1=\Phi_1\pp_j\bar v_1,\qquad
 (\pp_j\Phi_1)\pp_j v_1=(\pp_j\Phi_1)\pp_j\bar v_1.
\end{equation}
\end{subequations}

\step{Effect on reaction--relaxation dissipation}
For the untruncated potential $\Phi_{\rm raw}$, the reaction and
relaxation terms in \eqref{eq:ratios} and \eqref{eq:filter} contribute
$\psi^{s+1}\Pi_{\rm raw}$ to the dissipation, where
\[
 \begin{aligned}
 \RR(w,v_3,p)
 &:=\sum_{i=1}^3 v_i\pp_{v_i}\Phi_{\rm raw}
 =wC(w,p)+v_3^{1+\tau}-1,\\
 \Pi_{\rm raw}(w,v_3,p)
 &:=(w+v_3-1)\RR(w,v_3,p)-\kappa(p)(v_3-p)f_p(w,p).
 \end{aligned}
\]

For the truncated potential, \eqref{eq:multipliers} and
$(v_1-\bar v_1)\Phi_1=0$ give $\sum_{i=1}^3 v_i\Phi_i=\RR(\bar w,v_3,p)$.
The competition factor $\NN=w+v_3-1$ in \eqref{eq:ratios}, however,
still involves the untruncated $w$. Thus the reaction--relaxation
contribution becomes $\psi^{s+1}\Pi$, where
\begin{subequations}
\begin{equation}\label{eq:Pi}
 \Pi=\NN\RR(\bar w,v_3,p)-\kappa(p)(v_3-p)f_p(\bar w,p).
\end{equation}

Since
$\RR(\bar w,v_3,p)=\bar v_1\Phi_1+v_2C(\bar w,p)+v_3^{1+\tau}$,
the identity $(v_1-\bar v_1)\Phi_1=0$ yields
\begin{equation}\label{eq:trunc-reaction}
 \begin{aligned}
 \Pi-\Pi_{\rm raw}(\bar w,v_3,p)
 &=(v_1-\bar v_1)\RR(\bar w,v_3,p)\\
 &=(v_1-\bar v_1)\big[v_2 C(\bar w,p)+v_3^{1+\tau}\big]\ge0.
 \end{aligned}
\end{equation}
\end{subequations}
Thus, to ensure $\Pi\ge0$, it suffices to verify that
$\Pi_{\rm raw}(w,v_3,p)\ge0$ for all $w,v_3,p>0$. We use this
reduction in Section~\ref{sec:construction}.

\subsection{Gradient estimates}\label{sec:gradient-estimates}

We now examine the spatial gradient terms in the dissipation of the
base energy $\int_\Omega\psi^s\Phi\diff x$. For the two slower
dispersers, we identify conditions on the multiplier $C$ under which
the gradient loss reduces to a multiple of $|\nabla p|^2$ whose
coefficient depends only on $p$. This is the loss
that the gradient correction in Section~\ref{sec:correction} must
compensate for. For the fastest disperser, we express the gradient
contribution in terms of $g_j$ and $h_j$, as suggested by
\eqref{eq:filtergrad}.

\step{Spatial contributions of the three species}
Since the state variables range over compact subsets of
$(0,\infty)$, the local Lipschitz regularity established in
Section~\ref{sec:potential} gives
$\psi^{s-2}\Phi_i,\psi^{s-1}\Phi_i\in W^{1,\infty}(\Omega)$
for each fixed $t\ge0$. We integrate the two diffusion terms in
\eqref{eq:ratios} by parts, using the homogeneous Neumann conditions
for $v_i$ and $\psi v_i$, together with $s-2=-A$ and $s-1=\alpha$.
Combining the resulting terms with
$-dD\psi^s v_i\Phi_i|\hv|^2$ and factoring out $d\psi^s$, we
obtain the contribution of species~$i$ in coordinate direction~$j$:
\begin{equation}\label{eq:Qi}
 Q_{i,j}
 =(\pp_j\Phi_i-Ah_j\Phi_i)\pp_j v_i-D v_i\Phi_i h_j^2
  +\left(\frac{d_i}{d}-1\right)
   (\pp_j\Phi_i+\alpha h_j\Phi_i)(\pp_j v_i+v_i h_j).
\end{equation}
The full dissipation identity will be established in
Proposition~\ref{prop:identity}.

\step{The two slower dispersers}
Since $\Phi_1$ and $\Phi_2$ share the term $C(\bar w,p)$, we
estimate their contributions together. Set $Q_{0,j}=Q_{1,j}+Q_{2,j}$
and write
\[
 S_j=\pp_j C(\bar w,p)=C_w\pp_j\bar w+C_p\pp_j p,
\]
where $C_w$ and $C_p$ are evaluated at $(\bar w,p)$. The expansion
of $Q_{0,j}$ contains the term
\[
 \frac{S_j}{\alpha}\pp_j\bar w
 =\frac{S_j^2}{\alpha C_w}
  -\frac{C_p}{\alpha C_w}S_j\pp_j p.
\]

We use a fraction $1-\rho$ of the positive square to control the
mixed terms involving $\pp_j\log\bar v_1$ and $h_j$, reserving the
remaining fraction $\rho$ for the mixed term involving $\pp_j p$.
To facilitate the construction of the gradient correction, we
require the coefficient of the resulting gradient loss to depend
only on $p$.

Accordingly, suppose there exist functions $0<\rho=\rho(w,p)\le1$
and $M=M(p)\ge0$ such that, for all $w,p>0$,
\begin{equation}\label{eq:rho}
 1-\rho\ge\frac{A}{4-A}\frac{wC_w}{\alpha C},\qquad
 \frac{C_p^2}{4C_w\rho}=\tau p^{\tau-1}M(p).
\end{equation}

\begin{lemma}[Gradient cost for the two slower dispersers]
\label{lem:Q0}
Suppose that \eqref{eq:rho} holds. Then, for every $t\ge0$
and $j\in\{1,\ldots,n\}$,
\begin{equation}\label{eq:Q0}
 Q_{0,j}\ge
 -\frac{\tau}{\alpha}p^{\tau-1}M(p)(\pp_j p)^2
 \qquad\text{a.e. in }\Omega.
\end{equation}
\end{lemma}
\begin{proof}
Fix $t\ge0$ and $j\in\{1,\ldots,n\}$. All calculations below
hold almost everywhere in $\Omega$, and $C,C_w,C_p,\rho$ are
evaluated at $(\bar w,p)$. Set
\[
 \bar b=-\bar v_1\Phi_1=1-\bar v_1 C\in[0,1),\qquad
 \zeta=\pp_j\log\bar v_1.
\]
By \eqref{eq:multipliers},
$\pp_j\Phi_1=S_j+\pp_j\bar v_1/\bar v_1^2$.
Using \eqref{eq:trunc-gradient}, $v_1\Phi_1=-\bar b$, and
$D=A^2/4$, we obtain
\[
 \begin{aligned}
 Q_{1,j}
 &=(\pp_j\Phi_1-Ah_j\Phi_1)\pp_j\bar v_1-D\bar v_1\Phi_1 h_j^2\\
 &=\zeta^2+A\bar b h_j\zeta+D\bar b h_j^2+S_j\pp_j\bar v_1\\
 &=\bar b\left(\zeta+\frac A2 h_j\right)^2+\bar v_1 C\zeta^2
    +S_j\pp_j\bar v_1 .
 \end{aligned}
\]
For species~$2$, the identity $d_2/d-1=A/\alpha$ ensures
that the terms involving $Ch_j\pp_j v_2$ cancel. Thus
\[
 \begin{aligned}
 Q_{2,j}
 &=(S_j-Ah_jC)\pp_j v_2
   +\frac{A}{\alpha}(S_j+\alpha h_jC)(\pp_j v_2+v_2h_j)-DCv_2h_j^2\\
 &=(A-D)Cv_2h_j^2+\frac{S_j}{\alpha}(\pp_j v_2+Av_2h_j).
 \end{aligned}
\]
Adding the two expressions and using
$\alpha\pp_j\bar v_1+\pp_j v_2
=\pp_j\bar w-A\bar v_1\zeta$, we obtain
\begin{equation}\label{eq:beforeW}
 \begin{aligned}
 Q_{0,j}
 ={}&\bar b\left(\zeta+\frac A2 h_j\right)^2
     +\bar v_1 C\left(\zeta^2-\frac{A S_j}{\alpha C}\zeta\right)\\
 &+v_2 C\left((A-D)h_j^2+\frac{A S_j}{\alpha C}h_j\right)
     +\frac{S_j}{\alpha}\pp_j\bar w .
 \end{aligned}
\end{equation}
To obtain a bound depending on $\bar v_1$ and $v_2$ only through
their sum $\bar w$, we use $\zeta^2\ge(A-D)\zeta^2$, since $0<A-D<1$.
Completing the square and using $D=A^2/4$, we have
\[
 (A-D)y^2\pm\frac{A S_j}{\alpha C}y
 \ge-\frac{D S_j^2}{(A-D)\alpha^2 C^2}
 \qquad(y\in\R).
\]
Applying this estimate in \eqref{eq:beforeW} and using
$\bar b\ge0$ and $\bar v_1+v_2=\bar w$, we obtain
\[
 Q_{0,j}\ge
 \frac{S_j}{\alpha}\pp_j\bar w
 -\frac{D\bar w}{(A-D)\alpha^2 C}S_j^2.
\]
Since $D/(A-D)=A/(4-A)$ and
$S_j=C_w\pp_j\bar w+C_p\pp_j p$, the first inequality in
\eqref{eq:rho} gives
\[
 \begin{aligned}
 Q_{0,j}
 &\ge\frac{1}{\alpha C_w}
   \left[\left(1-\frac{A}{4-A}
   \frac{\bar w C_w}{\alpha C}\right)S_j^2
   -C_p S_j\pp_j p\right]\\
 &\ge\frac{\rho S_j^2-C_p S_j\pp_j p}{\alpha C_w}\\
 &\ge-\frac{C_p^2}{4\alpha C_w\rho}(\pp_j p)^2.
 \end{aligned}
\]
The second relation in \eqref{eq:rho} now yields
\eqref{eq:Q0}.
\end{proof}

\step{The fastest disperser}
Guided by the forcing term in \eqref{eq:filtergrad}, we write
$Q_{3,j}$ as a quadratic form in $g_j$ and $h_j$.
Introduce the coefficients
\begin{equation}\label{eq:HGamma}
 H=\alpha+\frac{\alpha(A-D)}{\tau},\qquad
 \Gamma=\alpha+\beta-\frac{\alpha(\beta-1)}{\tau}.
\end{equation}
Substituting $d_3/d=\beta/\alpha$, $\Phi_3=v_3^\tau$, and
$\pp_j v_3=g_j-v_3 h_j$ into \eqref{eq:Qi}, we find
\[
 \begin{aligned}
 v_3^{1-\tau}Q_{3,j}
 ={}&\tau(g_j-v_3h_j)^2
 -Av_3h_j(g_j-v_3h_j)-Dv_3^2h_j^2\\
 &+\left(\frac{\beta}{\alpha}-1\right)
 \big[\tau g_j+(\alpha-\tau)v_3h_j\big]g_j.
 \end{aligned}
\]
Collecting terms and using $A=1-\alpha$, we obtain
\begin{equation}\label{eq:thirdflux}
 Q_{3,j}
 =\frac{\tau}{\alpha}v_3^{\tau-1}
  \big(\beta g_j^2-\Gamma v_3 h_j g_j+H v_3^2 h_j^2\big).
\end{equation}

\subsection{Gradient correction and the energy dissipation identity}\label{sec:correction}

The gradient correction is designed to compensate for
the gradient loss identified in Lemma~\ref{lem:Q0}
and to provide additional terms for controlling the
quadratic form in \eqref{eq:thirdflux}. To achieve the first objective, we exploit
the damping in \eqref{eq:filtergrad} to generate a positive
multiple of $p^{\tau-1}(\pp_j p)^2$ in the dissipation.

\step{Exploiting the gradient damping}
We seek a correction of the form $G_j=G_j(p,Y_j,h_j)$.
Since $p$ and $Y_j$ satisfy \eqref{eq:filter} and
\eqref{eq:filtergrad}, respectively, and $h_j$ is independent
of time, differentiating $G_j$ in time introduces no higher-order
spatial derivatives. Moreover, both $\pp_t p$ and $\pp_t Y_j$
contain a factor $\psi$. We therefore assign $G_j$ the weight
$d\psi^{s-1}$ in the energy to match the weight $d\psi^s$ of
the spatial dissipation terms.

After factoring out $d\psi^s$, the contribution of the correction
to the dissipation is $-\psi^{-1}\pp_t G_j$. Where $G_j$ is
$C^1$ in $(p,Y_j)$, the chain rule and
$\kappa(p)Y_j=\pp_j p$ give
\[
 \begin{aligned}
 -\frac{1}{\psi}\pp_t G_j
 ={}&(\pp_{Y_j}G_j)\pp_j p\\
 &+(\pp_{Y_j}G_j)(ph_j-g_j)
   -\kappa(p)(v_3-p)\pp_p G_j.
 \end{aligned}
\]

The first term on the right comes from the damping in
\eqref{eq:filtergrad}. To obtain a contribution of
$(\tau/\alpha)\lambda p^{\tau-1}(\pp_j p)^2$ with $\lambda>0$,
we choose $\pp_{Y_j}G_j$ to contain
\[
 \frac{\tau}{\alpha}\lambda p^{\tau-1}\pp_j p
 =\frac{\tau}{\alpha}\lambda\kappa(p)p^{\tau-1}Y_j.
\]
This determines the coefficient of $Y_j^2$ in the correction.

\step{Choice of the gradient correction}
To control the mixed terms in the dissipation, we first add a term
proportional to $h_jY_j$. Omitting the common factor $\tau/\alpha$
for the moment, we see that $\chi p^\tau h_jY_j$ contributes
$-\chi p^\tau h_jg_j$, which has the same homogeneity as the
mixed term in \eqref{eq:thirdflux}, and modifies
the coefficients of both $h_j\pp_j p$ and $h_j^2$.

To adjust the coefficient of $h_j^2$ independently of the
mixed terms, we add $E(p)h_j^2$. Since $h_j$ is independent
of time, this contributes
$-\kappa(p)E'(p)(v_3-p)h_j^2$ to the dissipation.
Choosing $\kappa(p)E'(p)=ep^\tau$ yields
$ep^{1+\tau}(1-v_3/p)h_j^2$.

Thus, for $\lambda>0$ and $\chi,e\in\R$, we take
\begin{equation}\label{eq:G}
 \begin{aligned}
 G_j&=\frac{\tau}{\alpha}
   \left(\frac{\lambda}{2}\kappa(p)p^{\tau-1}Y_j^2
         +\chi p^\tau h_jY_j+E(p)h_j^2\right),\\
 E(p)&=e\int_1^p\frac{\zeta^\tau}{\kappa(\zeta)}\diff\zeta .
 \end{aligned}
\end{equation}

Since $\kappa$ is positive and locally Lipschitz,
$E\in C^1((0,\infty))$ and $G_j$ is locally Lipschitz
in $(p,Y_j,h_j)$.

To differentiate the coefficient of $Y_j^2$, set
$\mu(p)=p\kappa'(p)/\kappa(p)$ on each smooth piece of
$\kappa$. Since
$p(\kappa p^{\tau-1})'=(\tau-1+\mu)\kappa p^{\tau-1}$,
the chain rule gives
\begin{equation}\label{eq:Gderivative}
 \begin{aligned}
 -\frac{\alpha}{\tau\psi}\pp_t G_j
 ={}&(\lambda p^{\tau-1}\pp_j p+\chi p^\tau h_j)
     (ph_j+\pp_j p-g_j)\\
 &-\frac{\lambda}{2}(\tau-1+\mu)p^{\tau-2}
     (v_3-p)(\pp_j p)^2\\
 &-\tau\chi p^{\tau-1}(v_3-p)h_j\pp_j p
     -e p^\tau(v_3-p)h_j^2 .
 \end{aligned}
\end{equation}

\step{The augmented energy}
Combining the truncated potential from Section~\ref{sec:potential}
with the gradient correction in \eqref{eq:G}, we define
\begin{equation}\label{eq:energy}
 \LL(t)=\int_\Omega\psi^s\Phi\diff x
        +d\int_\Omega\psi^{s-1}G\diff x,
 \qquad G=\sum_{j=1}^n G_j.
\end{equation}

No sign condition on the gradient correction is needed to ensure
that $\LL$ is bounded along the orbit. The orbit bounds on $\KK$,
together with \eqref{eq:pcompact} and the uniform bound on
$\nabla Y$, keep the arguments of $\Phi$ and $G_j$ in compact
subsets of their respective domains. By continuity, for every
fixed choice of the parameters,
\[
 \sup_{t\ge0}|\LL(t)|<\infty.
\]

We now justify the preceding calculations and derive the full
dissipation identity for $\LL$.

\begin{proposition}[Energy dissipation identity]
\label{prop:identity}
The augmented energy $\LL$ defined in \eqref{eq:energy} is
bounded and locally absolutely continuous on $[0,\infty)$.
For almost every $t>0$,
\begin{equation}\label{eq:diss}
 -\LL'(t)=\int_\Omega\psi^{s+1}\Pi\diff x
          +d\int_\Omega\psi^s\sum_{j=1}^n Q_j\diff x,
\end{equation}
where $\Pi$ is defined in \eqref{eq:Pi} and
\begin{equation}\label{eq:Qexact}
 Q_j=Q_{0,j}+Q_{3,j}-\psi^{-1}\pp_t G_j,
 \qquad Q_{0,j}=Q_{1,j}+Q_{2,j}.
\end{equation}
Here $Q_{i,j}$ is given by \eqref{eq:Qi} for $i=1,2,3$.
The derivative $\pp_t G_j$ is given by
\eqref{eq:Gderivative} almost everywhere in
$\Omega\times(0,\infty)$, with either one-sided value
of $\mu$ at each breakpoint of $\kappa$.
\end{proposition}
\begin{proof}
\step{Step 1. Differentiation in time}
The orbit bounds
at the beginning of this section, together with
\eqref{eq:filter} and \eqref{eq:filtergrad}, give uniform bounds
on $\pp_t v_i$, $\pp_t p$, and $\pp_t Y_j$. Since $\Phi$ and
$G_j$ are locally Lipschitz and their arguments remain in compact
subsets of their domains, the integrands in \eqref{eq:energy}
are Lipschitz in time uniformly in $x$. In particular, $\LL$
is locally absolutely continuous on $[0,\infty)$.

Fix $x\in\Om$. By Section~\ref{sec:potential}, $\Phi$ is $C^1$,
so the usual chain rule applies even at the truncation threshold.
Moreover, $p$ and $Y_j$ are $C^1$ in time by \eqref{eq:filter}
and \eqref{eq:filtergrad}. Thus \eqref{eq:Gderivative} holds
whenever $p(x,t)$ is not a breakpoint of $\kappa$.

Let $p_0$ be a breakpoint of $\kappa$. At every nonisolated
point $t$ of the level set $\{t>0:p(x,t)=p_0\}$,
differentiability gives $\pp_t p(x,t)=0$. Hence
$p(x,t+\delta)-p(x,t)=o(|\delta|)$ as $\delta\to0$,
and the local Lipschitz continuity of $\kappa$ implies
$\pp_t(\kappa(p))(x,t)=0$. Moreover, $v_3=p$ by \eqref{eq:filter}.
The term involving $\mu$ in \eqref{eq:Gderivative} therefore
vanishes, so either one-sided value of $\mu$ gives the same
derivative. Since each level set has at most countably many
isolated points and $\kappa$ has only finitely many breakpoints,
\eqref{eq:Gderivative} holds for almost every $t>0$.

Fix either one-sided value of $\mu$ at each breakpoint.
The right-hand side of \eqref{eq:Gderivative} is then
measurable and bounded on $\Omega\times(0,T)$ for every
$T>0$, since $\mu$ is bounded on the range of $p$.
Integrating the pointwise identities in time and applying
Fubini's theorem, we obtain, for almost every $t>0$,
\[
 -\LL'(t)
 =-\int_\Omega\psi^s\left(\sum_{i=1}^3\Phi_i\pp_t v_i
   +\Phi_p\pp_t p\right)\diff x
  -d\int_\Omega\psi^{s-1}\sum_{j=1}^n\pp_t G_j\diff x,
\]
where $\pp_t G_j$ is given by \eqref{eq:Gderivative}
for almost every $x\in\Omega$.

\step{Step 2. Integration by parts and collection of terms}
We substitute \eqref{eq:ratios} and \eqref{eq:filter} into the
identity obtained in Step~1. By \eqref{eq:Pi}, the zeroth-order
terms contribute
\[
 \psi^{s+1}\Pi
 -dD\psi^s|\hv|^2\sum_{i=1}^3 v_i\Phi_i
\]
to the integrand.

As noted in Section~\ref{sec:gradient-estimates}, both
$\psi^{s-2}\Phi_i$ and $\psi^{s-1}\Phi_i$ belong to
$W^{1,\infty}(\Omega)$. We may therefore integrate the two diffusion
terms in \eqref{eq:ratios} by parts, with no boundary contributions
under the Neumann conditions. For the resulting integrands, the product rule
and the identities $s-2=-A$ and $s-1=\alpha$ give
\begin{align*}
 \pp_j(\psi^{s-2}\Phi_i)\,\psi^2\pp_j v_i
   &=\psi^s(\pp_j\Phi_i-Ah_j\Phi_i)\pp_j v_i,\\
 \pp_j(\psi^{s-1}\Phi_i)\,\pp_j(\psi v_i)
   &=\psi^s(\pp_j\Phi_i+\alpha h_j\Phi_i)
     (\pp_j v_i+v_i h_j).
\end{align*}

Multiplying these expressions by $d$ and $d_i-d$, respectively,
and adding $-dD\psi^s v_i\Phi_i h_j^2$, we obtain
$d\psi^s Q_{i,j}$ by \eqref{eq:Qi}. Summing over the three
species and including the contribution
$-d\psi^{s-1}\pp_t G_j$ of the gradient correction gives
$d\psi^s Q_j$ by \eqref{eq:Qexact}. Summing over $j$ and
integrating over $\Omega$ yields \eqref{eq:diss}.
\end{proof}

\subsection{A dissipation criterion}\label{sec:criterion}

By \eqref{eq:diss}, strict dissipation follows if
$\Pi\ge0$ and $Q_j\ge c h_j^2$ almost everywhere along
the orbit, with a constant $c>0$ independent of time. We reduce the latter estimate to a
lower bound for a quadratic form in two variables. We then
derive a $p$-independent lower bound under a compatibility condition
on $M$ and $\mu$.

\step{The reduced quadratic form}
To extract a common factor from the three contributions to
$Q_j$ in \eqref{eq:Qexact}, set
\begin{equation}\label{eq:scales}
 r=\frac{v_3}{p},\qquad B_j=\pp_j\log p .
\end{equation}

Using \eqref{eq:Q0}, \eqref{eq:thirdflux}, and
\eqref{eq:Gderivative}, we substitute $v_3=pr$ and
$\pp_j p=pB_j$ and factor out $(\tau/\alpha)p^{1+\tau}$.
Since the coefficient of $(g_j/p)^2$ is positive, we can
eliminate $g_j/p$ by completing the square:
\[
 \begin{aligned}
 &\beta r^{\tau-1}\left(\frac{g_j}{p}\right)^2
 -\big[(\Gamma r^\tau+\chi)h_j+\lambda B_j\big]\frac{g_j}{p}\\
 &\qquad\ge -\frac{r^{1-\tau}}{4\beta}
             \big[(\Gamma r^\tau+\chi)h_j+\lambda B_j\big]^2 .
 \end{aligned}
\]

Combining this estimate with the remaining terms gives,
almost everywhere in $\Omega\times(0,\infty)$,
\begin{equation}\label{eq:costbound}
 Q_j\ge\frac{\tau}{\alpha}p^{1+\tau}\QQ(p,r;h_j,B_j),
\end{equation}
where the reduced quadratic form in $h,B\in\R$ is
\begin{equation}\label{eq:reduced}
 \begin{aligned}
 \QQ(p,r;h,B)={}&
 \big[H r^{1+\tau}+e(1-r)+\chi\big]h^2
 +\big[\lambda+\chi-\tau\chi(r-1)\big]h B\\
 &+b_\lambda(p,r)B^2
  -\frac{r^{1-\tau}}{4\beta}
   \big[(\Gamma r^\tau+\chi)h+\lambda B\big]^2 .
 \end{aligned}
\end{equation}
All explicit dependence on $p$ is contained in
$b_\lambda(p,r)$, given by
\begin{equation}\label{eq:Bcost}
 \begin{aligned}
 2b_\lambda(p,r)
 &=2\lambda-2M(p)+\lambda(1-\tau-\mu(p))(r-1)\\
 &=\lambda(1+\tau)-\big[2M(p)-\lambda\mu(p)\big]
   +\lambda(1-\tau-\mu(p))r .
 \end{aligned}
\end{equation}

At a breakpoint of $\kappa$, the two one-sided values of
$\mu$ give the same value of $b_\lambda(p,r)$ when $r=1$.

We can now combine Proposition~\ref{prop:identity} with
\eqref{eq:costbound} to formulate a criterion for excluding
nonempty compact invariant sets in $\mathcal X_{++}$, as
required by the reduction in Section~\ref{sec:boundary}.

\begin{proposition}[Dissipation criterion]
\label{prop:criterion}
Let $f$ and $\kappa$ satisfy the assumptions imposed in
Sections~\ref{sec:potential} and~\ref{sec:relaxation},
respectively. Suppose that there exist parameters
$\tau\in(0,\alpha]$, $\lambda>0$, and $\chi,e\in\R$, and
functions $0<\rho=\rho(w,p)\le1$ and $M=M(p)\ge0$, such that
the following conditions hold.
\begin{enumerate}
\item \emph{Gradient cost.}
The functions $\rho$ and $M$ satisfy \eqref{eq:rho}
for all $w,p>0$.

\item \emph{Reaction--relaxation dissipation.}
The quantity $\Pi$ defined in \eqref{eq:Pi} satisfies
$\Pi\ge0$ for all $v_1,v_2,v_3,p>0$.

\item \emph{Coercivity in the $h$-direction.}
For every compact set $K\subset(0,\infty)^2$, there exists
$\delta>0$ such that
\[
 \QQ(p,r;h,B)\ge\delta h^2
 \qquad\text{for all }(p,r)\in K,\quad h,B\in\R.
\]
At each breakpoint of $\kappa$, this inequality is required
for both one-sided values of $\mu$.
\end{enumerate}
Then \eqref{eq:model} admits no nonempty compact invariant
set contained in $\mathcal X_{++}$.
\end{proposition}
\begin{proof}
Suppose, to the contrary, that there exists a nonempty compact
invariant set $\KK\subset\mathcal X_{++}$. Fix a forward orbit
$u(\cdot,t)$ in $\KK$. Since $v_3$ is uniformly bounded above
and away from zero, \eqref{eq:pcompact} and $r=v_3/p$ imply
that $(p,r)$ remains in a compact set
$K_0\subset(0,\infty)^2$.

\begingroup
\postdisplaypenalty=10000
Under condition~(i), the estimate \eqref{eq:costbound} holds.
Applying condition~(iii) on $K_0$, we obtain
\[
 Q_j\ge\frac{\tau}{\alpha}p^{1+\tau}\delta h_j^2
      \ge c h_j^2
\]
almost everywhere in $\Omega\times(0,\infty)$, where $c>0$
is independent of $x$, $t$, and $j$ by the uniform lower bound
for $p$ in \eqref{eq:pcompact}. Summing over $j$ and
using condition~(ii) in \eqref{eq:diss} gives, for almost
every $t>0$,
\[
 -\LL'(t)\ge c_0\int_\Omega\psi^s|\nabla\log\psi|^2\diff x>0,
\]
where $c_0=dc>0$.
\par\endgroup

Since $\psi$ is time-independent and nonconstant on the
connected domain $\Omega$, the right-hand side is a strictly
positive constant. By the local absolute continuity of
$\LL$, integration in time gives $\LL(t)\to-\infty$ as
$t\to\infty$, contradicting the boundedness of $\LL$ in
Proposition~\ref{prop:identity}.
\end{proof}

\step{A compatibility condition}
Condition~(iii) of Proposition~\ref{prop:criterion} couples
the choice of the scalar parameters $(\tau,\lambda,\chi,e)$
to the construction of $f$ and $\kappa$ through $M$ and $\mu$.
To separate these choices, we seek a lower bound for
$\QQ(p,r;h,B)$ that is independent of $p$. By
\eqref{eq:reduced}, it suffices to bound $b_\lambda(p,r)$
from below by a function of $r$ alone.

Because $r-1$ changes sign, we use the second representation
in \eqref{eq:Bcost}, which expresses $2b_\lambda(p,r)$ as an
affine function of $r$. Since $r>0$, it suffices to bound
the intercept and slope from below. This requires upper bounds
on $2M(p)-\lambda\mu(p)$ and $\mu(p)$, respectively.

To obtain a bound valid for every $\lambda\ge\lambda_0>0$,
we impose $\mu\ge0$, so that
$2M-\lambda\mu\le2M-\lambda_0\mu$.
It therefore suffices to bound $2M-\lambda_0\mu$
from above. Guided by the construction of the potential in
Section~\ref{sec:construction}, we take $(1+\tau)/2$ as
the reference upper bound for $M$.

Specifically, for some $\lambda_0>0$ and $\mu_*\ge0$, we impose
the compatibility condition
\begin{equation}\label{eq:compatibility}
 0\le\mu(p)\le\mu_*,\qquad
 2M(p)+\lambda_0\big(\mu_*-\mu(p)\big)\le 1+\tau
 \qquad(p>0).
\end{equation}
At each breakpoint of $\kappa$, \eqref{eq:compatibility} is
required for both one-sided values of $\mu$. In particular,
$M(p)\le(1+\tau)/2$, with equality possible only when
$\mu(p)=\mu_*$.

\begin{lemma}[A $p$-independent lower bound]
\label{lem:trade}
Suppose that \eqref{eq:compatibility} holds for some
$\lambda_0>0$ and $\mu_*\ge0$. For any $\lambda\ge\lambda_0$,
let $\QQ_*(r;h,B)$ denote the quadratic form obtained by
replacing $b_\lambda(p,r)$ in \eqref{eq:reduced} with $b_*(r)$,
where
\begin{equation}\label{eq:affine}
 2b_*(r)=(\lambda-1)(1+\tau)+\lambda_0\mu_*
         +\lambda(1-\tau-\mu_*)r.
\end{equation}
Then, for all $p,r>0$ and $h,B\in\R$,
\begin{equation}\label{eq:trade}
 \QQ(p,r;h,B)\ge\QQ_*(r;h,B).
\end{equation}
\end{lemma}
\begin{proof}
Fix $p,r>0$, taking either one-sided value of $\mu(p)$ if
$p$ is a breakpoint of $\kappa$. Subtracting \eqref{eq:affine}
from \eqref{eq:Bcost}, we obtain
\[
 \begin{aligned}
 2\big(b_\lambda(p,r)-b_*(r)\big)
 ={}&1+\tau-2M(p)-\lambda_0\big(\mu_*-\mu(p)\big)\\
 &+(\lambda-\lambda_0)\mu(p)
   +\lambda\big(\mu_*-\mu(p)\big)r.
 \end{aligned}
\]
The right-hand side is nonnegative by \eqref{eq:compatibility}
and $\lambda\ge\lambda_0$. Hence
$\QQ-\QQ_*=(b_\lambda-b_*)B^2\ge0$, proving \eqref{eq:trade}.
\end{proof}

\begin{samepage}
\step{The remaining tasks}
Proposition~\ref{prop:criterion} and Lemma~\ref{lem:trade}
reduce the proof to the following two tasks.
\begin{enumerate}
\item \emph{Scalar parameters.}
In Section~\ref{sec:coercivity}, we determine the scalar parameters
and a target pair $(\lambda_0,\mu_*)$ in each of the regimes
$1<\beta<3/2$ and $\beta\ge3/2$ so that
$\lambda\ge\lambda_0$ and $\QQ_*$ is coercive in the
$h$-direction.

\item \emph{Potential and relaxation rate.}
In Section~\ref{sec:construction}, we construct the coupling function
$f$ depending only on $\tau$ and satisfying the gradient-cost
condition \eqref{eq:rho}. In Section~\ref{sec:rates-proof},
we choose the relaxation rate $\kappa$ for each regime so that
\eqref{eq:compatibility} holds for the corresponding target
pair and $\Pi\ge0$.
\end{enumerate}
\end{samepage}

\begin{table}[H]
\centering
\caption{Notation for the augmented energy and its dissipation (Sections~\ref{sec:energy}--\ref{sec:rates-proof}).}
\label{tab:notation}
\footnotesize
\setlength{\aboverulesep}{1.6pt}
\setlength{\belowrulesep}{2pt}
\setlength{\tabcolsep}{3pt}
\renewcommand{\arraystretch}{0.99}
\begin{tabular*}{\linewidth}{@{\extracolsep{\fill}}lll@{}}
\toprule
Symbol & Definition or reference & Role \\
\midrule
\multicolumn{3}{@{}l}{\textit{Normalization}}\\
$d,\alpha,\beta$ & $d=d_1,\ \alpha=d_1/d_2,\ \beta=d_3/d_2$ & Diffusion scale and ratios~\eqref{eq:parameters} \\
$s,A,D$ & $s=1+\alpha,\ A=1-\alpha,\ D=A^2/4$ & Weight and profile constants~\eqref{eq:parameters} \\
$\psi,\hv,h_j$ & \eqref{eq:profile}, $\hv=\nabla\log\psi,\ h_j=\pp_j\log\psi$ & Profile and its log-gradient~\eqref{eq:gradnames} \\
$v_i,w,\NN$ & $v_i=u_i/\psi,\ w=v_1+v_2,\ \NN=w+v_3-1$ & Normalized densities and excess \\
\midrule
\multicolumn{3}{@{}l}{\textit{Relaxation}}\\
$p,\kappa,\mu$ & \eqref{eq:filter}, $\mu(p)=p\kappa'(p)/\kappa(p)$ & Relaxation variable, rate and slope \\
$Y,Y_j$ & $Y=\int_1^p\frac{\diff\zeta}{\kappa(\zeta)},\ Y_j=\pp_j p/\kappa(p)$ & Transformed variable and gradient~\eqref{eq:gradnames} \\
$g_j$ & $g_j=\psi^{-1}\pp_j u_3$~\eqref{eq:gradnames} & Scaled gradient of $u_3$ \\
\midrule
\multicolumn{3}{@{}l}{\textit{Potential and truncation}}\\
$\tau$ & $0<\tau\le\alpha$ & Exponent in $\Phi_3=v_3^\tau$ \\
$f,C$ & $C(w,p)=f_w(w,p)>0,\ C_w>0$ & Coupling function and its $w$-derivative \\
$\xi$ & $\xi C(\xi+v_2,p)=1$ & Truncation threshold \\
$\bar v_1,\bar w$ & $\bar v_1=\min(v_1,\xi),\ \bar w=\bar v_1+v_2$ & Truncated density and sum \\
$\Phi,\Phi_i$ & \eqref{eq:potential}, $\Phi_i=\pp_{v_i}\Phi$ & Potential and multipliers \\
\midrule
\multicolumn{3}{@{}l}{\textit{Gradient estimates and correction}}\\
$\rho,M(p)$ & \eqref{eq:rho} & Gradient cost for species 1 and 2 \\
$H,\Gamma$ & \eqref{eq:HGamma} & Quadratic form coefficients for species 3 \\
$\lambda,\chi,e,\ G_j,G$ & \eqref{eq:G}, $G=\sum_{j=1}^n G_j$ & Correction parameters and terms \\
\midrule
\multicolumn{3}{@{}l}{\textit{Energy and dissipation}}\\
$\LL,\Pi$ & \eqref{eq:energy}, \eqref{eq:Pi} & Energy and reaction--relaxation dissipation \\
$Q_{i,j},Q_j$ & \eqref{eq:Qi}, \eqref{eq:Qexact} & Species and total gradient contributions \\
$r,B_j$ & $r=v_3/p,\ B_j=\pp_j\log p$~\eqref{eq:scales} & Ratio and log-gradient of $p$ \\
$\lambda_0,\mu_*$ & \eqref{eq:compatibility} & Compatibility parameters \\
$b_\lambda,b_*$ & \eqref{eq:Bcost}, \eqref{eq:affine} & Affine coefficients in the reduced forms \\
$\QQ,\QQ_*$ & \eqref{eq:reduced}, Lemma~\ref{lem:trade} & Reduced quadratic forms \\
\bottomrule
\end{tabular*}
\end{table}

\section{Coercivity of the reduced quadratic form}\label{sec:coercivity}
To address task~(i) of Section~\ref{sec:criterion},
we seek parameters with $\lambda\ge\lambda_0$ such that
the quadratic form $\QQ_*$ in
Lemma~\ref{lem:trade} satisfies
\[
 \QQ_*(r;h,B)\ge\delta h^2
 \qquad(r>0,\ h,B\in\R)
\]
for some $\delta>0$ depending only on $\alpha$ and $\beta$.
Recall that $r=v_3/p$, while $h$ and $B$ represent the corresponding
components of $\nabla\log\psi$ and $\nabla\log p$.
These parameters must also be compatible with the construction
of $f$ and $\kappa$ in
Sections~\ref{sec:construction} and~\ref{sec:rates-proof}.

\begin{samepage}
For $1<\beta<3/2$, we make the negative square in $\QQ_*$
independent of $h$ and establish coercivity by tangent
estimates at $r=1$. For $\beta\ge3/2$, we use the limiting
quadratic form as $\alpha\uparrow1$ to guide the choice of
parameters and reduce the coercivity estimate to the
borderline case $\beta=3/2$.
Section~\ref{sec:targets} summarizes the resulting target
conditions in Table~\ref{tab:targets}.
\par\end{samepage}

\subsection{The case \texorpdfstring{$1<\beta<3/2$}{1 < beta < 3/2}}
\label{sec:small}
We set $\Gamma=\chi=0$ to eliminate $h$ from the negative
square in \eqref{eq:reduced}. By \eqref{eq:HGamma}, this gives
\[
 \tau=\frac{\alpha(\beta-1)}{\beta+\alpha},
 \qquad
 \sup_{0<\alpha<1}\tau=\frac{\beta-1}{\beta+1}.
\]
The supremum is less than $1/5$ precisely when
$1<\beta<3/2$. Thus $\tau$ satisfies the bound
$\tau\le1/5$ used in the reaction--relaxation
dissipation estimate in Section~\ref{sec:rates-proof}.
This choice also gives $\tau<1/5$ at $\beta=3/2$,
but we include the borderline case in
Section~\ref{sec:large}.

\step{Choice of the parameters}
We choose the remaining parameters so that, after a
preliminary estimate of the coefficient of $r^{1-\tau}$,
the tangent bounds at $r=1$ cancel the terms linear in
$r-1$. Specifically, we set
\begin{equation}\label{eq:nearparameters}
 \tau=\frac{\alpha(\beta-1)}{\beta+\alpha},\qquad
 \lambda=1+\tau,\qquad \chi=0,\qquad e=H(1+\tau),
\end{equation}
and prescribe the compatibility parameters
\begin{equation}\label{eq:neartarget}
 \lambda_0=1+\tau,\qquad \mu_*=\frac{1-\tau^2}{2}.
\end{equation}

\begin{lemma}[Coercivity for $1<\beta<3/2$]\label{lem:near}
Let $1<\beta<3/2$ and choose the parameters as in
\eqref{eq:nearparameters} and \eqref{eq:neartarget}.
Then $0<\tau<\min\{\alpha,1/5\}$ and $H>1$.
Moreover, the quadratic form $\QQ_*$ in Lemma~\ref{lem:trade}
satisfies
\[
 \QQ_*(r;h,B)\ge
 (H-1)h^2+\left(h+\frac{\lambda}{2}B\right)^2
 \qquad(r>0,\ h,B\in\R).
\]
\end{lemma}
\begin{proof}
\step{Step 1. Reduction of the quadratic form}
By \eqref{eq:nearparameters},
$0<\tau<\min\{\alpha,1/5\}$.
Since $A-D=A(1-A/4)>3A/4$ and
$(\beta+\alpha)/(\beta-1)>3$, we obtain
\[
 H=\alpha+(A-D)\frac{\beta+\alpha}{\beta-1}
 >\alpha+\frac94A>1.
\]

With $\lambda=\lambda_0=1+\tau$, \eqref{eq:affine} becomes
\[
 b_*(r)=\frac{\lambda}{2}
        +\frac{\lambda(1-\tau-\mu_*)}{2}(r-1).
\]
Using $\Gamma=\chi=0$ and $e=H\lambda$, we thus obtain
\begin{equation}\label{eq:nearreduced}
 \begin{aligned}
 \QQ_*(r;h,B)={}&H\big[r^{1+\tau}-\lambda(r-1)\big]h^2
                  +\lambda hB\\
 &+\left[\frac{\lambda}{2}
         +\frac{\lambda(1-\tau-\mu_*)}{2}(r-1)
         -\frac{\lambda^2}{4\beta}r^{1-\tau}\right]B^2 .
 \end{aligned}
\end{equation}

\step{Step 2. Tangent estimates at $r=1$}
By convexity, $r^{1+\tau}\ge1+\lambda(r-1)$, so the
coefficient of $h^2$ in \eqref{eq:nearreduced} is at least $H$.

To estimate the coefficient of $B^2$, observe that
\[
 1-\tau-\frac{\lambda}{\beta}
 =\frac{A(\beta-1)}{\beta+\alpha}>0,\qquad
 1-\tau-\mu_*=\frac{(1-\tau)^2}{2},
\]
by \eqref{eq:nearparameters} and \eqref{eq:neartarget}.
Since $r^{1-\tau}$ is concave, we have
\[
 \begin{aligned}
 \frac{\lambda^2}{4\beta}r^{1-\tau}
 &\le\frac{\lambda(1-\tau)}{4}r^{1-\tau}\\
 &\le\frac{\lambda(1-\tau)}{4}
      \big[1+(1-\tau)(r-1)\big]\\
 &=\frac{\lambda(1-\tau)}{4}
   +\frac{\lambda(1-\tau-\mu_*)}{2}(r-1).
 \end{aligned}
\]
The terms linear in $r-1$ thus cancel, so the coefficient
of $B^2$ is at least
\[
 \frac{\lambda}{2}-\frac{\lambda(1-\tau)}{4}
 =\frac{\lambda^2}{4}.
\]

Substituting both bounds into \eqref{eq:nearreduced} yields
\[
 \QQ_*(r;h,B)\ge Hh^2+\lambda hB+\frac{\lambda^2}{4}B^2
 =(H-1)h^2+\left(h+\frac{\lambda}{2}B\right)^2 .
 \qedhere
\]
\end{proof}

\subsection{The case \texorpdfstring{$\beta\ge3/2$}{beta >= 3/2}}
\label{sec:large}

For $\beta>3/2$ and $\alpha$ sufficiently close to $1$,
the choice $\Gamma=0$ in Section~\ref{sec:small} violates
the bound $\tau\le1/5$ required for the corresponding
reaction--relaxation dissipation estimate in Section~\ref{sec:rates-proof}.
We give a second construction that also covers the borderline
case $\beta=3/2$.
Setting $\tau=\alpha$ gives $1+\tau=s$, $H=1-D$, and
$\Gamma=s$ by \eqref{eq:HGamma}. In particular, $\Gamma$
is independent of $\beta$. We prescribe the compatibility
parameters
\begin{equation}\label{eq:fartarget}
 \lambda_0=\frac{2s}{3},\qquad \mu_*=\frac{A^2}{2}.
\end{equation}

Under the compatibility condition
\eqref{eq:compatibility}, Lemma~\ref{lem:trade}
gives the lower bound \eqref{eq:trade} for every
$\lambda\ge\lambda_0$. To guide the choice of $(\lambda,\chi,e)$,
we first examine the limit $\alpha\uparrow1$, in which
the two slower diffusion rates approach each other.

\step{The limiting quadratic form as $\alpha\uparrow1$}
Fix $\beta>1$. We seek parameters such that $\lambda$ has
the same limit as $\lambda_0$, namely $4/3$, while
$\chi\to\chi_*$ and $e\to e_*$ as $\alpha\uparrow1$.
For fixed $r>0$ and $h,B\in\R$, the limiting quadratic form
\[
 \QQ_\beta^{\rm lim}(r;h,B)
 :=\lim_{\alpha\uparrow1}\QQ_*(r;h,B)
\]
must be nonnegative if $\QQ_*$ is nonnegative for every
$\alpha\in(0,1)$.

By \eqref{eq:affine}, $b_*(r)\to1/3$ for each fixed $r>0$.
At $r=1$, the limiting form can therefore be written as
\[
 \begin{aligned}
 \QQ_\beta^{\rm lim}(1;h,B)
 ={}&(h+B)\left[(1+\chi_*)h+\frac13B\right]\\
 &-\frac{1}{4\beta}
   \left[(2+\chi_*)h+\frac43B\right]^2.
 \end{aligned}
\]
\begingroup
\postdisplaypenalty=10000
Taking $(h,B)=(1,-1)$, we find
\[
 0\le\QQ_\beta^{\rm lim}(1;1,-1)
 =-\frac{1}{4\beta}\left(\chi_*+\frac23\right)^2,
\]
which forces $\chi_*=-2/3$.
\endgroup

With $\chi_*=-2/3$, the same direction gives
\[
 \QQ_\beta^{\rm lim}(r;1,-1)
 =\left(\frac43-e_*\right)(r-1)
  +\left(1-\frac1\beta\right)(r-1)^2.
\]
Since the right-hand side must attain its minimum at $r=1$,
we conclude that $e_*=4/3$.

\step{The threshold $\beta=3/2$}
With these limiting values, the quadratic form admits
the decomposition
\begin{equation}\label{eq:limitingform}
 27\QQ_\beta^{\rm lim}(r;h,B)
 =\big[(3r-4)h-B\big]^2
 +\frac{2\beta-3}{\beta}\big[(3r-1)h+2B\big]^2.
\end{equation}
Hence the limiting form is nonnegative for $\beta\ge3/2$.

Conversely, taking $h=1$ and $B=3r-4$ to eliminate the
first square gives
\[
 \QQ_\beta^{\rm lim}(r;1,3r-4)
 =\frac{3(2\beta-3)}{\beta}(r-1)^2<0
\]
whenever $1<\beta<3/2$ and $r\ne1$.
Thus $\beta=3/2$ is the exact threshold for nonnegativity
of this limiting form.

\step{Choice of the parameters}
At $\beta=3/2$, the limiting form in \eqref{eq:limitingform}
reduces to a single square that vanishes along $B=(3r-4)h$.
For each fixed $\alpha\in(0,1)$, we seek a coercivity
estimate uniform in $r>0$ at $\beta=3/2$.

The base values $(\lambda_0,-2/3,\lambda_0)$ have the
required limit as $\alpha\uparrow1$. We perturb these values while preserving
their limit. The perturbation is chosen to facilitate the
factorization of the two auxiliary quadratic forms in Step~2
of the proof below. Specifically, we set
\begin{equation}\label{eq:farparameters}
 \tau=\alpha,\qquad
 (\lambda,\chi,e)
 =\left(\lambda_0,-\frac23,\lambda_0\right)
  +\frac{\alpha A}{3}(1,-1,2).
\end{equation}

\begin{lemma}[Coercivity for $\beta\ge3/2$]\label{lem:far}
Let $\beta\ge3/2$ and choose the parameters as in
\eqref{eq:fartarget} and \eqref{eq:farparameters}.
Then $\lambda>\lambda_0$, and the quadratic form $\QQ_*$
in Lemma~\ref{lem:trade} satisfies
\[
 \QQ_*(r;h,B)\ge\delta(h^2+B^2)
 \qquad(r>0,\ h,B\in\R)
\]
for some constant $\delta>0$ depending only on $\alpha$.
\end{lemma}
\begin{proof}
\step{Step 1. Reduction to $\beta=3/2$}
By \eqref{eq:farparameters},
$\lambda-\lambda_0=\alpha A/3>0$.
Since $\Gamma=s$, the only dependence of $\QQ_*$ on $\beta$
is through the factor $-1/(4\beta)$ multiplying the square
in \eqref{eq:reduced}. Thus $\QQ_*$ is nondecreasing in
$\beta$, and it suffices to consider $\beta=3/2$.

Using $A+s=2$, we obtain from \eqref{eq:affine}
\begin{equation}\label{eq:farB}
 b_*(r)=\frac{s}{2}(\lambda-1)+\frac{sA^2}{6}
         +\frac{\lambda As}{4}r.
\end{equation}
To isolate the fractional powers of $r$, set
\[
 y=r^A,\qquad
 J=1-D-\frac{s^2}{6}=\frac{s(7-5\alpha)}{12}>0.
\]
Then $yr^\alpha=r$ and $yr^{2\alpha}=r^s=r^2/y$.

We now expand the negative square in \eqref{eq:reduced}
at $\beta=3/2$. By \eqref{eq:farB} and the monotonicity
in $\beta$, we obtain
\begin{equation}\label{eq:farreduced}
 \QQ_*(r;h,B)\ge
 J\frac{r^2}{y}h^2-\frac{y}{6}(\chi h+\lambda B)^2+C_0+rC_1,
\end{equation}
where $C_0$ and $C_1$ are quadratic forms in $(h,B)$
with coefficients depending only on $\alpha$, given by
\begin{equation}\label{eq:farforms}
 \begin{aligned}
 C_0&=(e+\chi)h^2+(\lambda+s\chi)hB
      +\frac{s}{2}\left(\lambda-1+\frac{A^2}{3}\right)B^2,\\
 C_1&=-\left(e+\frac{s\chi}{3}\right)h^2
      -\left(\alpha\chi+\frac{s\lambda}{3}\right)hB
      +\frac{\lambda As}{4}B^2 .
 \end{aligned}
\end{equation}

\step{Step 2. Reduction to two quadratic forms}
To eliminate $1/y$ from the lower bound in
\eqref{eq:farreduced}, we use the following identity
for any linear form $X=X(h,B)$:
\[
 J\frac{r^2}{y}h^2
 =\left(\sqrt{\frac{J}{y}}\,rh
       -\sqrt{\frac{y}{J}}\,X\right)^2
  +2rhX-\frac{y}{J}X^2.
\]

We choose $X$ so that the square on the right converges
to the limiting form $\QQ_{3/2}^{\rm lim}(r;h,B)$
in \eqref{eq:limitingform} as $\alpha\uparrow1$.
Since $J\to1/3$ and $y\to1$, this requires
$X\to(4h+B)/9$. We choose the following perturbation of
this limiting linear form and define $N_0$ accordingly.
\begin{equation}\label{eq:linearform}
 X=\frac{4h+B}{9}+\frac{A}{9}\big[(1+3\alpha)h-B\big],
 \qquad
 N_0=\frac{(\chi h+\lambda B)^2}{6}+\frac{X^2}{J}.
\end{equation}

Substituting the identity above into \eqref{eq:farreduced}
and discarding the nonnegative square, we obtain
\[
 \begin{aligned}
 \QQ_*(r;h,B)
 &\ge C_0+r(C_1+2hX)-yN_0\\
 &\ge (C_0-\alpha N_0)+r(C_1+2hX-AN_0),
 \end{aligned}
\]
where the second inequality follows from $N_0\ge0$
and the concavity bound $r^A\le\alpha+Ar$.

We now consider the coefficients in the last lower bound
at $\alpha=0$ and $\alpha=1$ by continuous extension.
At $\alpha=1$, the concavity bound is an equality and,
for $\beta=3/2$, \eqref{eq:farreduced} is an equality
with the discarded square equal to the entire limiting
form in \eqref{eq:limitingform}. The remaining affine function of $r$ therefore
vanishes identically, so both $C_0-\alpha N_0$ and
$C_1+2hX-AN_0$ vanish.
Moreover, \eqref{eq:farparameters} and \eqref{eq:farforms}
give $C_0=0$ at $\alpha=0$.
Factoring out $\alpha A$ and $A$, respectively, gives
\begin{equation}\label{eq:split}
 \QQ_*(r;h,B)\ge\alpha A P_0+ArP_1,\qquad
 P_0=\frac{C_0-\alpha N_0}{\alpha A},\qquad
 P_1=\frac{C_1+2hX-A N_0}{A},
\end{equation}
where $P_0$ and $P_1$ are quadratic forms in $(h,B)$.
The coefficients of the numerators defining $P_0$ and
$P_1$ are rational functions of $\alpha$ with denominators
nonzero on $[0,1]$, since $J>0$ there. The endpoint
identities above therefore allow the factors $\alpha A$
and $A$, respectively, to be canceled. Thus both forms
extend continuously to $[0,1]$.

\step{Step 3. Positive definiteness of $P_0$ and $P_1$}
For $i=0,1$, write
$P_i(h,B)=a_i h^2+2c_i hB+b_i B^2$
and set $\det P_i=a_i b_i-c_i^2$.
Set $z=\alpha/(1-\alpha)$, so that $\alpha=z/(1+z)$.

Expanding \eqref{eq:farforms}--\eqref{eq:split} with
\eqref{eq:farparameters}, we obtain
\begin{align*}
 2916s(7-5\alpha)(1+z)^6\det P_0
 &=638+3928z+8488z^2+8221z^3\\
 &\quad+4189z^4+1072z^5+68z^6,\\[3pt]
 5832s(7-5\alpha)(1+z)^9\det P_1
 &=184+1620z+5878z^2+13309z^3\\
 &\quad+25780z^4+44764z^5+55434z^6\\
 &\quad+39730z^7+13848z^8+1656z^9.
\end{align*}
Since all coefficients on the right are positive,
both determinants are positive for $0\le\alpha<1$.

By \eqref{eq:farparameters}, \eqref{eq:farforms},
and \eqref{eq:linearform},
\[
 C_0(0,1)=\frac{\alpha s}{6},\qquad
 C_1(0,1)=\frac{\lambda As}{4},\qquad
 X(0,1)=\frac{\alpha}{9}.
\]
Hence \eqref{eq:linearform} and \eqref{eq:split} give
\[
 \lim_{\alpha\downarrow0}P_0(0,1)
 =\lim_{\alpha\downarrow0}P_1(0,1)
 =\frac16-\frac{2}{27}=\frac5{54}.
\]
Since $\det P_i>0$, the coefficient $P_i(0,1)$
cannot vanish. By continuity it remains positive for
$0<\alpha<1$. Thus both forms are positive definite
throughout this interval.

Let $\sigma_0=\sigma_0(\alpha)>0$ be the smallest eigenvalue
of the symmetric matrix associated with $P_0$.
Since $P_1\ge0$, \eqref{eq:split} yields
\[
 \QQ_*(r;h,B)\ge\alpha A P_0(h,B)
 \ge\alpha A\sigma_0(h^2+B^2).
\]
This proves the lemma with $\delta=\alpha A\sigma_0$.
\end{proof}

\subsection{Target conditions for the potential and relaxation rate}
\label{sec:targets}

In both regimes, the chosen parameters satisfy
$\lambda\ge\lambda_0$, and Lemmas~\ref{lem:near}
and~\ref{lem:far} establish the required coercivity
of $\QQ_*$. This completes task~(i) of
Section~\ref{sec:criterion}. Once
\eqref{eq:compatibility} is verified for the corresponding
target pair $(\lambda_0,\mu_*)$, Lemma~\ref{lem:trade} gives
\[
 \QQ(p,r;h,B)\ge\QQ_*(r;h,B)\ge\delta h^2
 \qquad(p,r>0,\ h,B\in\R)
\]
for some $\delta>0$ depending only on $\alpha$ and $\beta$.
The estimate holds for both one-sided values of $\mu$ at
each breakpoint of $\kappa$, as required by condition~(iii)
of Proposition~\ref{prop:criterion}.

In each regime, the target pair depends only on $\tau$,
by \eqref{eq:neartarget} for $1<\beta<3/2$ and
\eqref{eq:fartarget} with $\tau=\alpha$ for $\beta\ge3/2$.
Table~\ref{tab:targets} lists the selected exponents and
target pairs, together with the ranges of $\tau$ covered
by the relaxation rate construction in
Section~\ref{sec:rates-proof}.

\begingroup
\setlength{\intextsep}{6pt}
\begin{table}[H]
\centering
\caption{Choices of $\tau$ and target compatibility
parameters in the two regimes.}
\label{tab:targets}
\small
\renewcommand{\arraystretch}{1.35}
\begin{tabular}{@{}lcccc@{}}
\toprule
Regime & Selected $\tau$ & $\lambda_0$ & $\mu_*$
& Range of $\tau$ in Section~\ref{sec:rates-proof} \\
\midrule
Near ($1<\beta<3/2$)
& $\dfrac{\alpha(\beta-1)}{\beta+\alpha}$
& $1+\tau$
& $\dfrac{1-\tau^2}{2}$
& $0<\tau\le\min\{\alpha,1/5\}$ \\[8pt]
Far ($\beta\ge3/2$)
& $\alpha$
& $\dfrac{2(1+\tau)}{3}$
& $\dfrac{(1-\tau)^2}{2}$
& $0<\tau\le\alpha$ \\[4pt]
\bottomrule
\end{tabular}
\end{table}
\endgroup

It remains to complete task~(ii) of
Section~\ref{sec:criterion}. We construct a single family
of coupling functions $f$ indexed by $\tau$ and choose
the relaxation rate $\kappa$ separately for the two regimes.

\clearpage
\section{Construction of the potential and dissipation estimates}\label{sec:construction}

Throughout this section, we fix $0<\tau\le\alpha<1$.
In Section~\ref{sec:multiplier-cost}, we construct a
coupling function $f$ and associated functions $\rho$
and $M$ satisfying \eqref{eq:rho}.
For this choice of $f$, we establish a global bound on the
gradient cost $M(p)$ and a sharper estimate for $0<p\le1$
in Section~\ref{sec:gradient-cost}.
Section~\ref{sec:reaction} gives a sufficient condition
on $\kappa$ for nonnegative reaction--relaxation
dissipation. We verify this condition together with
\eqref{eq:compatibility} in Section~\ref{sec:rates-proof}.

\subsection{Construction of the potential}\label{sec:multiplier-cost}

We first derive two matching conditions for $f$.
Guided by these conditions and \eqref{eq:rho}, we choose
the multiplier $C=f_w$ and recover $f$ by integration.

\step{Matching conditions}
Recall from Section~\ref{sec:potential} that it suffices to ensure
the nonnegativity of the untruncated reaction--relaxation dissipation
\[
 \Pi_{\rm raw}(w,v_3,p)
 =(w+v_3-1)\big(wC(w,p)+v_3^{1+\tau}-1\big)
 -\kappa(p)(v_3-p)f_p(w,p).
\]
Fix $0<p<1$. Along $v_3=p$, the relaxation term vanishes
and $w+p-1$ changes sign at $w=1-p$.
Along $w=1-v_3$, the competition term vanishes and
the remaining expression is
$-\kappa(p)(v_3-p)f_p(1-v_3,p)$.
Since $v_3-p$ changes sign at $v_3=p$, continuity
and the positivity of $\kappa$ imply that
nonnegativity of $\Pi_{\rm raw}$ requires
the matching conditions
\begin{equation}\label{eq:matching}
 C(1-p,p)=c(p),\qquad f_p(1-p,p)=0
 \qquad(0<p<1),
\end{equation}
where
\begin{equation}\label{eq:c}
 c(p)=\frac{1-p^{1+\tau}}{1-p}
     =(1+\tau)\int_0^1(1-u+up)^\tau\diff u,
 \qquad c(1)=1+\tau.
\end{equation}

Since $0<\tau<1$, the integral representation defines
a smooth, strictly increasing and strictly concave function
$c$ on $(0,\infty)$. Differentiating under the integral
sign gives
\[
 c'(1)=\frac{(1+\tau)\tau}{2},\qquad
 c''(1)=\frac{(1+\tau)\tau(\tau-1)}{3}.
\]

\step{Choice and normalization of the multiplier $C$}
The second condition in \eqref{eq:rho} requires
$C_p^2/(C_w\rho)$ to be independent of $w$.
If $C$ depends on $w$ and $p$ through $w+Z(p)$, then
$C_p=Z'(p)C_w$, so it suffices to make $C_w/\rho$
independent of $w$.

We therefore choose a concave power function, normalized
by $C(0,1)=1+\tau$, as follows from \eqref{eq:matching}
by continuity.
\[
 C(w,p)=(1+\tau)
 \left(\frac{w+Z(p)}{Z(1)}\right)^\gamma,
\]
where $0<\gamma<1$ and $Z$ is a positive $C^1$ function
to be determined. Setting
\[
 \rho(w,p)=\frac{C_w(w,p)}{C_w(0,p)}
 =\left(\frac{Z(p)}{w+Z(p)}\right)^{1-\gamma},
\]
we have $0<\rho\le1$ and obtain
\[
 M(p)=\frac{p^{1-\tau}}{4\tau}Z'(p)^2 C_w(0,p).
\]

The matching and compatibility conditions together
determine $Z(1)$. Indeed, differentiating
$C(1-p,p)=c(p)$ and letting $p\uparrow1$, we obtain
\[
 C_p(0,1)=C_w(0,1)+c'(1).
\]
Writing $m_0=C_w(0,1)>0$ and letting $w\downarrow0$
in the second relation of \eqref{eq:rho} at $p=1$,
we obtain, since $\rho(0,1)=1$,
\begin{equation}\label{eq:costatone}
 M(1)=\frac{(m_0+c'(1))^2}{4\tau m_0}
     =\frac{1+\tau}{2}
      +\frac{(m_0-c'(1))^2}{4\tau m_0}.
\end{equation}
Since \eqref{eq:compatibility} requires
$M(1)\le(1+\tau)/2$, equality must hold, and hence
\[
 \frac{(1+\tau)\gamma}{Z(1)}
 =m_0=c'(1)=\frac{\tau(1+\tau)}{2}.
\]
Thus, setting $k=\tau/\gamma$, we obtain $Z(1)=2/k$.

To express $Z$ in terms of $c$, set
\[
 X_0(p)=\left(\frac{c(p)}{1+\tau}\right)^{1/\tau}.
\]
The first matching condition in \eqref{eq:matching}
then gives
\[
 Z(p)=\frac{2}{k}X_0(p)^k+p-1
 \qquad(0<p\le1).
\]

\step{Choice of the exponent $k$}
The compatibility condition \eqref{eq:compatibility}
and the first inequality in \eqref{eq:rho} impose
opposite restrictions on $k$.

Since $M(1)=(1+\tau)/2$ by \eqref{eq:costatone} and the normalization
above, the bound $M(p)\le(1+\tau)/2$
requires the left derivative of $M$ at $p=1$ to be
nonnegative. For $p\le1$ sufficiently close to $1$,
we have $Z(p)>0$ by continuity, and the normalized
gradient cost takes the form
\begin{equation}\label{eq:costformula}
 \frac{2M(p)}{1+\tau}
 =p^{1-\tau}\left(\frac{Z'(p)}{2}\right)^2
            \left(\frac{kZ(p)}{2}\right)^{\gamma-1}.
\end{equation}
Using the values of $c'(1)$ and $c''(1)$, we find
\[
 X_0'(1)=\frac12,\qquad
 X_0''(1)=\frac{\tau-1}{12}.
\]
Differentiating the expression for $Z$ therefore gives
\[
 Z'(1^-)=2,\qquad Z''(1^-)=\frac{3k+\tau-4}{6}.
\]
Hence
\begin{equation}\label{eq:costslope}
 \left.\frac{\diff}{\diff p}
 \left(\frac{2M(p)}{1+\tau}\right)\right|_{p=1^-}
 =1-\tau+Z''(1^-)+(\gamma-1)k
 =\frac{2+\tau-3k}{6}.
\end{equation}
Thus $k\le(2+\tau)/3$.

On the other hand, the first inequality in \eqref{eq:rho}
imposes a lower bound on $k$. Indeed, at $p=1$,
\[
 \lim_{w\downarrow0}\frac{(1-\rho)C}{wC_w}
 =\frac{1-\gamma}{\gamma}
 =\frac{k-\tau}{\tau}.
\]
Combining the two necessary conditions, we obtain
\[
 \frac{\tau A}{\alpha(4-A)}
 \le k-\tau\le\frac{2(1-\tau)}{3}.
\]

Since $A=1-\alpha$ and $\tau\le\alpha$,
\[
 \frac{\tau A}{\alpha(4-A)}
 \le\frac{1-\alpha}{3+\alpha}
 <\frac{1-\tau}{3}.
\]
We therefore choose
\begin{equation}\label{eq:filterparameters}
 a=\frac{1-\tau}{3},\qquad
 k=\tau+a=\frac{1+2\tau}{3},\qquad
 \gamma=\frac{\tau}{k}.
\end{equation}
Then $\tau<k<1$, and the derivative in
\eqref{eq:costslope} equals $(1-\tau)/6>0$.
The identity $3a=1-\tau$ will also simplify the estimate
of $Z'$ in Section~\ref{sec:gradient-cost}.

\step{Positivity and extension of $Z$}
To prove the positivity of $Z$, we establish the lower
bound
\begin{equation}\label{eq:meanlower}
 X_0(p)^k\ge\frac{1+p^k}{2}\qquad(0<p\le1),
\end{equation}
which will also be used in the gradient and
reaction--relaxation estimates below.

Equality holds at $p=1$. For $0<p<1$, let
$m_k=(1+p^k)/2$. By \eqref{eq:c} and the change of
variables $u=y^k$,
\[
 \begin{aligned}
 (1-p)\big(X_0(p)^\tau-m_k^\gamma\big)
 &=\int_p^1(y^\tau-m_k^\gamma)\diff y\\
 &=\frac1k\int_{p^k}^1
 u^{1/k-1}(u^\gamma-m_k^\gamma)\diff u.
 \end{aligned}
\]
Applying the tangent inequality for the concave function
$u\mapsto u^\gamma$ at $u$, we obtain
$u^\gamma-m_k^\gamma\ge
\gamma u^{\gamma-1}(u-m_k)$.
Since $1/k+\gamma-2=a/k>0$ by
\eqref{eq:filterparameters}, it follows that
\[
 u^{1/k-1}(u^\gamma-m_k^\gamma)
 \ge\gamma u^{a/k}(u-m_k)
 \ge\gamma m_k^{a/k}(u-m_k),
\]
where the last inequality follows from
$(u^{a/k}-m_k^{a/k})(u-m_k)\ge0$.
The right-hand side integrates to zero over $[p^k,1]$,
since $m_k$ is the midpoint of this interval.
Thus $X_0(p)^\tau\ge m_k^\gamma$, which proves
\eqref{eq:meanlower} because $\gamma=\tau/k$.

It now follows from \eqref{eq:meanlower} and $k<1$ that
\[
 \frac{kZ(p)}2=X_0(p)^k-\frac{k}{2}(1-p)
 \ge\frac{1+p^k-k(1-p)}2
 \ge\frac{1-k}{2}>0
 \qquad(0<p\le1).
\]

For $p\ge1$, we choose the extension $Z(p)=2p^k/k$
so that the normalized gradient cost is a decreasing
power of $p$, as shown in
Section~\ref{sec:gradient-cost}.
Since $Z(1)=2/k$ and $Z'(1^-)=2$, the extended function
$Z$ is positive and $C^1$ on $(0,\infty)$.
Collecting the formulas, we obtain
\begin{equation}\label{eq:K}
 \begin{aligned}
 Z(p)&=\begin{cases}
 \dfrac{2}{k}X_0(p)^k+p-1,&0<p\le1,\\[7pt]
 \dfrac{2}{k}p^k,&p\ge1,
 \end{cases}\\
 C(w,p)&=(1+\tau)
 \left[\frac{k}{2}\big(w+Z(p)\big)\right]^\gamma,
 \qquad
 \rho(w,p)=
 \left(\frac{Z(p)}{w+Z(p)}\right)^{1-\gamma}.
 \end{aligned}
\end{equation}

The second condition in \eqref{eq:rho} now holds for
all $p>0$, with $M$ given by \eqref{eq:costformula}.
To verify the first, we use the tangent line to
$y\mapsto y^{1-\gamma}$ at $1$ and the choice of $k$
in \eqref{eq:filterparameters} to obtain
\[
 1-\rho\ge(1-\gamma)\frac{w}{w+Z(p)}
 =\frac{1-\tau}{3\tau}\frac{wC_w}{C}
 \ge\frac{A}{4-A}\frac{wC_w}{\alpha C}.
\]

\step{Construction of $f$}
It remains to recover $f$ from $C$ and enforce the
second matching condition in \eqref{eq:matching}.
Integrating $f_w=C$ with respect to $w$ gives
\[
 f(w,p)=\frac{(w+Z(p))C(w,p)}{1+\gamma}+h(p),
 \qquad
 f_p(w,p)=Z'(p)C(w,p)+h'(p).
\]
Thus the matching conditions \eqref{eq:matching}
require $h'(p)=-Z'(p)c(p)$ for $0<p<1$.

For $p\ge1$, we choose $h'(p)=-Z'(p)c(1)$.
This ensures that $f_p\ge0$, since $Z'(p)>0$ and
\[
 C(w,p)\ge C(0,p)=(1+\tau)p^\tau
 \ge1+\tau=c(1).
\]

Integrating $h'$ and fixing the additive constant
by $f(0,1)=0$, we obtain
\begin{equation}\label{eq:primitive}
 f(w,p)=\frac{(w+Z(p))C(w,p)-2(1+\tau)/k}{1+\gamma}
        -\int_1^p Z'(\zeta)c(\min(\zeta,1))\diff\zeta.
\end{equation}
By construction,
\begin{equation}\label{eq:fp}
 f_w=C,\qquad
 f_p=Z'(p)\big[C(w,p)-c(\min(p,1))\big].
\end{equation}
Since $Z$ is positive and $C^1$ and
$p\mapsto c(\min(p,1))$ is continuous, both $f$
and $C=f_w$ belong to
$C^1([0,\infty)\times(0,\infty))$.
Moreover, $C>0$ and $C_w>0$, as required in
Section~\ref{sec:potential}.

This completes the construction of $f$ satisfying
the matching conditions \eqref{eq:matching} and
the gradient-cost condition \eqref{eq:rho}.

\subsection{Estimates of the gradient cost}
\label{sec:gradient-cost}

We prove that $M(p)\le(1+\tau)/2$ for all $p>0$.
When $\mu(p)<\mu_*$, the compatibility condition
\eqref{eq:compatibility} requires a sharper bound.
We therefore construct an increasing majorant for
the normalized gradient cost $2M(p)/(1+\tau)$ on $(0,1]$, allowing us to control
the gradient cost on any interval $(0,p_0]$, $0<p_0\le1$,
by evaluating the majorant at $p_0$.

\step{Auxiliary estimates}
The power-law extension in \eqref{eq:K} leaves only
the range $0<p\le1$ to be estimated.
Since $\gamma-1=-a/k<0$, we estimate
\eqref{eq:costformula} by bounding $Z$ from below
and $Z'$ from above.

For $0<p\le1$, using \eqref{eq:K}, $X_0^\tau=c/(1+\tau)$ and
$k-\tau=a$, we obtain
\begin{equation}\label{eq:costinputs}
 \frac{kZ}{2}=X_0^k-\frac{k}{2}(1-p),\qquad
 Z'=1+X_0^a\frac{2c'}{(1+\tau)\tau}.
\end{equation}
The required lower bound for $Z$ follows from
\eqref{eq:meanlower}. Since $c'>0$, we have $Z'>0$,
and the next lemma provides the upper bounds for
$X_0$ and $c'$ needed to estimate $Z'$.

\begin{lemma}[Upper bounds for $X_0$ and $c'$]
\label{lem:matchingbounds}
For $0<p\le1$, set
\[
 I(p)=2\int_0^1\frac{u}{1-u+up}\diff u
 =\begin{cases}
 \dfrac{2(p-1-\log p)}{(1-p)^2},&0<p<1,\\[6pt]
 1,&p=1.
 \end{cases}
\]
Then
\begin{equation}\label{eq:powermean}
 X_0(p)\le\frac{1+p}{2},\qquad
 \frac{2c'(p)}{(1+\tau)\tau}\le I(p)^{1-\tau}.
\end{equation}
\end{lemma}
\begin{proof}
Set $y_p(u)=1-u+up$. Using \eqref{eq:c} and
differentiating under the integral sign, we obtain
\[
 \begin{aligned}
 X_0(p)^\tau
 &=\int_0^1 y_p(u)^\tau\diff u
 \le\left(\frac{1+p}{2}\right)^\tau,\\
 \frac{2c'(p)}{(1+\tau)\tau}
 &=\int_0^1\left(\frac{1}{y_p(u)}\right)^{1-\tau}
 \,2u\diff u
 \le I(p)^{1-\tau}.
 \end{aligned}
\]
Since $0<\tau<1$, both inequalities follow from
Jensen's inequality with respect to the probability
measures $\diff u$ and $2u\diff u$ on $[0,1]$,
respectively. The explicit formula for $I(p)$
follows by direct integration.
\end{proof}

\step{An increasing majorant}
In the following lemma, $L(p)$ arises from the
upper bound for $Z'$, while $R(p,k)$ arises from
the lower bound for $Z$.

\begin{lemma}[Bounds on the gradient cost]
\label{lem:cost}
For all $p>0$,
\begin{equation}\label{eq:maincost}
 0<M(p)\le\frac{1+\tau}{2},
\end{equation}
with equality in the upper bound if and only if $p=1$.

More precisely, for $0<p\le1$, define
\begin{equation}\label{eq:LR}
 L(p)=\frac{p^{1/3}}{2}
 \left(1+\frac{5+p}{6}I(p)\right),\qquad
 R(p,k)=\left(\frac{2p^k}{p^k+1-k(1-p)}\right)^{1/k}.
\end{equation}
The functions $L$ and $R(\cdot,k)$ are strictly
increasing on $(0,1]$, with $L(1)=R(1,k)=1$.
Moreover,
\begin{equation}\label{eq:majorant}
 \frac{2M(p)}{1+\tau}
 \le\big[L(p)^6R(p,k)\big]^a
 \qquad(0<p\le1).
\end{equation}
\end{lemma}
\begin{proof}
\step{Step 1. Construction of the majorant}
Since $Z>0$ and $Z'>0$ by \eqref{eq:K} and
\eqref{eq:costinputs}, \eqref{eq:costformula}
gives $M(p)>0$ for all $p>0$.

For $p\ge1$, substituting $kZ/2=p^k$ and
$Z'=2p^{k-1}$ into \eqref{eq:costformula} and using
$k\gamma=\tau$, we obtain $2M(p)/(1+\tau)=p^{k-1}\le1$, with equality
only at $p=1$ since $k<1$.

Now let $0<p\le1$. Using $1-\tau=3a$ and
$\gamma-1=-a/k$, we rewrite \eqref{eq:costformula} as
\[
 \frac{2M(p)}{1+\tau}
 =\left(p^a\frac{Z'}2\right)^2
  \left(\frac{2p^k}{kZ}\right)^{a/k}.
\]

To estimate the first factor, we use
\eqref{eq:costinputs} and \eqref{eq:powermean} to obtain
\[
 Z'\le1+X_0^a I(p)^{1-\tau}
    =1+\big(X_0^{1/3}I(p)\big)^{1-\tau}.
\]
By \eqref{eq:powermean} and the tangent line to
$y\mapsto y^{1/3}$ at $1$, we have
$X_0^{1/3}\le[(1+p)/2]^{1/3}\le(5+p)/6$.
Hence, by concavity of $y\mapsto y^{1-\tau}$,
\[
 p^a\frac{Z'}2
 \le p^a\frac{1+\big(X_0^{1/3}I(p)\big)^{3a}}2
 \le p^a\left(\frac{1+X_0^{1/3}I(p)}2\right)^{3a}
 \le L(p)^{3a}.
\]

For the second factor, \eqref{eq:meanlower} and
\eqref{eq:costinputs} give
\[
 \frac{kZ}{2}\ge\frac{1+p^k-k(1-p)}2>0,
 \qquad
 \left(\frac{2p^k}{kZ}\right)^{1/k}\le R(p,k).
\]
Combining the two estimates proves
\eqref{eq:majorant}.

\step{Step 2. Monotonicity of the majorant}
By \eqref{eq:LR},
\[
 \frac{\diff}{\diff p}R(p,k)^{-k}
 =-\frac{k(1-k)(1-p)}{2p^{k+1}}<0
 \qquad(0<p<1).
\]
Thus $R(\cdot,k)$ is strictly increasing on $(0,1]$.

For $0<p<1$, Lemma~\ref{lem:matchingbounds} and \eqref{eq:LR} give
\[
 \begin{aligned}
 L'(p)&=\frac{P_L(p)W_L(p)}{18p^{2/3}(1-p)^3},
 &P_L(p)&=2p^2+29p+5,\\
 W_L(p)&=\frac{-4p^3+27p^2-6p-17}{P_L(p)}-\log p.
 \end{aligned}
\]
A further differentiation gives
\[
 W_L'(p)=
 -\frac{(1-p)^2
 \big[8p^3+27p(p+1)+25(3p-1)^2\big]}
 {pP_L(p)^2}<0
 \qquad(0<p<1).
\]
Since $W_L(1)=0$, we have $W_L(p)>0$ and hence
$L'(p)>0$ for $0<p<1$.

Both functions are continuous at $1$, with
$L(1)=R(1,k)=1$. By strict monotonicity and $a>0$, \eqref{eq:majorant} gives
$M(p)<(1+\tau)/2$ for $0<p<1$. Together with Step~1, this proves
\eqref{eq:maincost} with the stated equality condition.
\end{proof}

\subsection{A criterion for nonnegative reaction--relaxation dissipation}\label{sec:reaction}

Having estimated the gradient cost, we turn to the
reaction--relaxation dissipation. Since the relaxation
term can have either sign, its control requires both
lower and upper bounds on $\kappa$.
We show that, under the lower bound $\kappa\ge1$ on
$(0,1]$ and a suitable power-law extension beyond $p=1$,
a single upper bound on $(0,1]$ suffices to ensure
$\Pi\ge0$.

\step{Auxiliary variables and secant slopes}
For $0<p<1$, the matching conditions
\eqref{eq:matching} suggest shifting the origin
to $(w,v_3)=(1-p,p)$.
Accordingly, for all $w,v_3,p>0$, set
\[
 U=w+p-1,\qquad V=v_3-p,\qquad
 \NN=U+V=w+v_3-1.
\]
In particular, $U>p-1$ and $V>-p$.
By \eqref{eq:trunc-reaction}, it suffices to prove
\begin{equation}\label{eq:beforeclip}
 \Pi_{\rm raw}
 =\NN\RR-\kappa(p)Vf_p(w,p)\ge0,
 \qquad \RR=wC(w,p)+v_3^{1+\tau}-1.
\end{equation}

For $0<p\le1$, set
\[
 Z_0(p)=Z(p)+1-p=\frac{2}{k}X_0(p)^k.
\]
Since $w+Z(p)=Z_0(p)+U$, the formula for $C$
in \eqref{eq:K} becomes
$C(w,p)=c(p)(1+U/Z_0)^\gamma$.
For fixed $p$, define the secant slope
\begin{equation}\label{eq:j}
 j(u)=c(p)\frac{(1+u/Z_0)^\gamma-1}{u},\qquad
 j_0=j(0)=\frac{\gamma c(p)}{Z_0}
 =\frac{(1+\tau)\tau}{2}X_0(p)^{-a},
\end{equation}
for $u>-Z_0$. Here the quotient is understood by
continuity at $u=0$, and the dependence of $j$ and
$j_0$ on $p$ is suppressed.

Since $u\mapsto(1+u/Z_0)^\gamma$ is strictly
increasing and strictly concave, $j$ is positive
and strictly decreasing.
Moreover, differentiating $C(1-p,p)=c(p)$ for $0<p<1$
and using $C_p=Z'C_w$ and $C_w(1-p,p)=j_0$, we obtain
\begin{equation}\label{eq:Lambda}
 (Z'-1)j_0=c'.
\end{equation}
This identity extends to $p=1$ by continuity.

By \eqref{eq:fp} and the definition of $j$,
\[
 C(w,p)-c(p)=Uj(U),\qquad
 f_p(w,p)=Z'(p)Uj(U).
\]
Since $Z'>0$ and $j(U)>0$, the relaxation term
$-\kappa Z'j(U)UV$ in \eqref{eq:beforeclip}
has the opposite sign to $UV$.

\step{A preliminary lower bound}
When $UV<0$, the relaxation term is positive.
To estimate its contribution from below, we derive
a lower bound on $(Z'-1)j(p)$. We also record an
upper bound on $j_0$ for use in Section~\ref{sec:rates-proof}.

\begin{lemma}[Estimates for the secant slopes]
\label{lem:lower}
For $0<p\le1$,
\begin{equation}\label{eq:lower}
 j_0\le\tau,\qquad
 (Z'-1)j(p)\ge
 \big(\sqrt{c(p)}-p^{\tau/2}\big)^2.
\end{equation}
\end{lemma}
\begin{proof}
Since $p^2\le p^{1+\tau}\le p$ for $0<p<1$ and
$c(1)=1+\tau$, \eqref{eq:c} and \eqref{eq:meanlower}
give
\[
 1\le c(p)\le1+p\le1+p^k\le kZ_0.
\]
Thus $j_0=\gamma c(p)/Z_0\le\gamma k=\tau$.

To prove the second inequality in \eqref{eq:lower},
we use the concavity of
$u\mapsto c(p)(1+u/Z_0)^\gamma$ to obtain
\[
 j(p)\ge j_0(1+p/Z_0)^{\gamma-1}
 \ge\frac{j_0}{1+p/Z_0}.
\]
Since $Z_0>1$, $c(p)\ge1$ and $p\le p^\tau$,
we have $1+p/Z_0\le c(p)+p^\tau$.
Together with \eqref{eq:Lambda}, this gives
\[
 (Z'-1)j(p)
 \ge\frac{c'(p)}{1+p/Z_0}
 \ge\frac{c'(p)}
 {\big(\sqrt{c(p)}+p^{\tau/2}\big)^2}.
\]
It therefore suffices to show that
$c'(p)\ge(c(p)-p^\tau)^2$.

For $0<p<1$, using
$c(p)-p^\tau=(1-p^\tau)/(1-p)$, we compute
\[
 (1-p)^2\big[c'(p)-(c(p)-p^\tau)^2\big]
 =p^\tau\big[1-p^\tau-\tau(1-p)\big]\ge0,
\]
where the inequality follows from the tangent bound
$p^\tau\le1+\tau(p-1)$.
The desired estimate extends to $p=1$ by continuity.
\end{proof}

\step{The dissipation criterion}
For $\kappa\ge1$, the lower bound in
\eqref{eq:lower} remains valid with $Z'$ replaced
by $\kappa Z'$.
To control the negative relaxation term when $UV>0$,
we impose the following upper bound on $\kappa Z'$.

\begin{proposition}[Nonnegative reaction--relaxation dissipation]
\label{prop:reaction}
Let $f$ be given by \eqref{eq:primitive}.
Suppose that $\kappa(p)\ge1$ for $0<p\le1$ and
\begin{equation}\label{eq:speedtest}
 \big(\kappa(p)Z'(p)+p-1\big)j_0
 \le c(p)+p^\tau
 \qquad(0<p\le1).
\end{equation}
Suppose further that
\[
 \kappa(p)=\kappa(1)p^{\mu_*}\qquad(p\ge1),
 \qquad 0\le\mu_*\le1-k=\frac{2(1-\tau)}3.
\]
Then $\Pi\ge0$ for all $v_1,v_2,v_3,p>0$.
\end{proposition}
\begin{proof}
It suffices to prove \eqref{eq:beforeclip}.
For $0<p\le1$, the matching conditions allow us to
express $\Pi_{\rm raw}$ in terms of $U^2$, $UV$ and $V^2$.
For $p\ge1$, we exploit the power-law extensions
of $Z$ and $\kappa$.
In both ranges, we distinguish cases according
to the sign of $UV$.

\step{Step 1. The range $0<p\le1$}
Using $C-c(p)=Uj(U)$ and
$(1-p)c(p)=1-p^{1+\tau}$, we write
$\RR=c_1U+c_2V$, where
\[
 c_1=c(p)+wj(U),\qquad
 c_2=\frac{v_3^{1+\tau}-p^{1+\tau}}{v_3-p},
\]
with $c_2=(1+\tau)p^\tau$ at $v_3=p$.
Clearly $c_1\ge c(p)>0$. Also $c_2>p^\tau$,
since for $v_3\ne p$,
$c_2-p^\tau=v_3(v_3^\tau-p^\tau)/(v_3-p)>0$.

Set $J_*=\kappa Z'+p-1$.
Since $\kappa\ge1$ and $Z'>1$ by
\eqref{eq:costinputs}, we have $J_*>0$.
Using $f_p=Z'Uj(U)$ and
$c_1-\kappa Z'j(U)=C(w,p)-J_*j(U)$,
we obtain from \eqref{eq:beforeclip}
\begin{equation}\label{eq:UV}
 \begin{aligned}
 \Pi_{\rm raw}
 &=c_1U^2+c_2V^2+[\mathcal F(U)+c_2]UV,\\
 \mathcal F(u)
 &=c(p)(1+u/Z_0)^\gamma-J_*j(u).
 \end{aligned}
\end{equation}

Since $J_*>0$ and $j$ is strictly decreasing,
$\mathcal F$ is strictly increasing.
Condition \eqref{eq:speedtest} controls the mixed
coefficient at $U=0$, since
\[
 \mathcal F(0)+c_2
 =c(p)-J_*j_0+c_2
 \ge c_2-p^\tau>0.
\]

If $UV=0$, only the nonnegative diagonal terms
in \eqref{eq:UV} remain.

\emph{Case 1a. $U>0$ and $V>0$.}
By monotonicity,
$\mathcal F(U)+c_2>\mathcal F(0)+c_2>0$,
so all three terms in \eqref{eq:UV} are positive.

\emph{Case 1b. $U<0$ and $V<0$.}
Here $p-1<U<0$ and $-p<V<0$.
To absorb the possibly negative mixed term into
$c_1U^2$, we show that
$\mathcal F(U)+c_2>c(p)U/p$.

Since $Z_0\ge(1+p)/k>1+p$ by \eqref{eq:meanlower},
we have $Z_0+(1-\gamma)U>Z_0+U>2p$.
By concavity,
$(1+U/Z_0)^{1-\gamma}\le1+(1-\gamma)U/Z_0$.
Hence, using $U<0$ and \eqref{eq:j}, we obtain
\[
 (1+U/Z_0)^\gamma
 \ge\frac{Z_0+U}{Z_0+(1-\gamma)U},
 \qquad
 j(U)\le\frac{\gamma c(p)}{Z_0+(1-\gamma)U}.
\]
Using $c_2>p^\tau$ and
$J_*j_0\le c(p)+p^\tau$ from \eqref{eq:speedtest},
we find
\[
 \begin{aligned}
 \mathcal F(U)+c_2
 &=c(p)+c_2-(J_*-U)j(U)\\
 &>c(p)+p^\tau
   -\frac{(J_*-U)\gamma c(p)}{Z_0+(1-\gamma)U}\\
 &\ge\frac{U[c(p)+(1-\gamma)p^\tau]}
           {Z_0+(1-\gamma)U}
 >\frac{c(p)}p U,
 \end{aligned}
\]
where the last inequality follows from $U<0$,
$c(p)+(1-\gamma)p^\tau\le2c(p)$ and
$Z_0+(1-\gamma)U>2p$.
Consequently, since $c_1\ge c(p)$ and $V>-p$,
\eqref{eq:UV} gives
\[
 \Pi_{\rm raw}>
 c(p)U^2\left(1+\frac Vp\right)+c_2V^2>0.
\]

For $UV<0$, the relaxation term is positive.
The competition term is also nonnegative if $|U|\ge|V|$.
Otherwise, we control its negative part using \eqref{eq:lower}.

\emph{Case 1c. $UV<0$ and $|U|\ge|V|$.}
Using $c(v_3)(v_3-1)=v_3^{1+\tau}-1$, we write
\[
 \NN\RR=c(v_3)\NN^2+w\NN(C-c(v_3)).
\]
Since $C-c(p)=Uj(U)$, $UV<0$ and $c$ is strictly
increasing, both $C-c(p)$ and $c(p)-c(v_3)$
have the sign of $U$.
As $\NN U\ge0$, it follows that $\NN\RR\ge0$.
Hence $\Pi_{\rm raw}>0$.

\emph{Case 1d. $UV<0$ and $|U|<|V|$.}
Here $\NN V>0$. Moreover, $U<p$, since this
is immediate for $U<0$, while $0<U<-V<p$
for $U>0$.
Thus $w<1$ and $j(U)>j(p)$.

Since $\NN V>0$, $c_2>p^\tau$ and
$\kappa Z'-w>\kappa Z'-1>0$, substituting
$c_1=c(p)+wj(U)$ into \eqref{eq:UV} gives
\[
 \begin{aligned}
 \Pi_{\rm raw}
 &=\NN(c(p)U+c_2V)+wj(U)U^2\\
 &\quad+j(U)(\kappa Z'-w)(-UV)\\
 &>\NN(c(p)U+p^\tau V)
   +j(p)(\kappa Z'-1)(-UV)\\
 &\ge\NN(c(p)U+p^\tau V)
   -\big(\sqrt{c(p)}-p^{\tau/2}\big)^2UV\\
 &=\big(\sqrt{c(p)}U+p^{\tau/2}V\big)^2
 \ge0,
 \end{aligned}
\]
where the second inequality follows from
\eqref{eq:lower} and $\kappa\ge1$.

\step{Step 2. The range $p\ge1$}
In this range $U>0$, and \eqref{eq:K} gives
\[
 C=(1+\tau)\left(p^k+\frac{kw}{2}\right)^\gamma
 \ge1+\tau,\qquad Z'=2p^{k-1}.
\]
By \eqref{eq:fp} and the convexity of
$y\mapsto y^{1+\tau}$,
\[
 f_p=Z'(C-(1+\tau))\ge0,\qquad
 \RR\ge(1+\tau)\NN.
\]

At $p=1$, we have $Z'=2$ and, by \eqref{eq:j},
$j_0=(1+\tau)\tau/2$.
Thus \eqref{eq:speedtest} gives
$\kappa(1)\le(2+\tau)/[(1+\tau)\tau]<2/\tau$.
Since $\kappa(1)\ge1$ and $-1<\mu_*+k-1\le0$,
the power-law extension of $\kappa$ yields
\begin{equation}\label{eq:upperrate}
 \frac2p\le\kappa(p)Z'(p)
 =2\kappa(1)p^{\mu_*+k-1}
 <\frac4\tau
 \qquad(p\ge1).
\end{equation}
We use the upper bound when $V\ge0$ and the
lower bound when $V<0$.

\emph{Case 2a. $V\ge0$.}
By concavity of $y\mapsto y^\gamma$ and
$y\mapsto y^k$, and using $\gamma k=\tau$, we obtain
\[
 \begin{aligned}
 C-(1+\tau)
 &\le(1+\tau)\gamma\left(p^k-1+\frac{kw}{2}\right)\\
 &\le\tau(1+\tau)\left(p-1+\frac w2\right)
 \le\tau(1+\tau)U.
 \end{aligned}
\]
Hence $\kappa f_p\le4(1+\tau)U$ by
\eqref{eq:upperrate}.
Since $\NN=U+V>0$, it follows that
\[
 \Pi_{\rm raw}
 \ge(1+\tau)\big[(U+V)^2-4UV\big]
 =(1+\tau)(U-V)^2\ge0.
\]

\emph{Case 2b. $V<0$.}
If $\NN\ge0$, then $\NN\RR\ge0$ and
$-\kappa Vf_p\ge0$.
Suppose henceforth that $\NN<0$, so that
$0<w<1$ and $0<v_3<1$.
Set $\Delta_C=C-(1+\tau)$.
Using $p^k\ge1$ and the tangent inequality for
$y^\gamma$ at $y=1+kw/2$, we obtain
\[
 \begin{aligned}
 \Delta_C&\ge(1+\tau)
 \left[\left(1+\frac{kw}{2}\right)^\gamma-1\right]\\
 &\ge\frac{\tau(1+\tau)w}{2}
 \left(1+\frac{kw}{2}\right)^{\gamma-1}
 \ge\frac{\tau(1+\tau)w}{2+kw}
 >\frac{\tau w}{3}.
 \end{aligned}
\]

Since $v_3^{1+\tau}\le v_3$, we have
$\RR\le\NN+w(\Delta_C+\tau)$.
Moreover, $p-v_3\ge p(1-v_3)=p(w-\NN)$,
so the lower bound in \eqref{eq:upperrate} gives
\[
 -\kappa Vf_p=(p-v_3)\kappa Z'\Delta_C
 \ge2(w-\NN)\Delta_C.
\]
Combining these estimates and using $\NN<0$,
we obtain
\[
 \begin{aligned}
 \Pi_{\rm raw}
 &\ge\NN^2+\tau w\NN+
     \big[2w-(2-w)\NN\big]\Delta_C\\
 &\ge\NN^2+\tau w\NN+2w\Delta_C\\
 &>\left(\NN+\frac{\tau w}{2}\right)^2\ge0,
 \end{aligned}
\]
where the strict inequality follows from
$2w\Delta_C>2\tau w^2/3>\tau^2w^2/4$.
\end{proof}

\step{An explicit upper bound for the relaxation rate}
For use in Section~\ref{sec:rates-proof}, we rewrite
\eqref{eq:speedtest} as an upper bound on $\kappa(p)$.
By \eqref{eq:Lambda}, $Z'j_0=j_0+c'$, and differentiating
\eqref{eq:c} gives $(1-p)c'=c-(1+\tau)p^\tau$.
Hence \eqref{eq:speedtest} can be written as
\[
 \begin{aligned}
 \kappa(p)(j_0+c')
 &\le (1-p)j_0+c(p)+p^\tau\\
 &=(1-p)(j_0+c')+(2+\tau)p^\tau.
 \end{aligned}
\]
Since $j_0+c'>0$, this is equivalent to
\begin{equation}\label{eq:rateceiling}
 \kappa(p)\le 1-p+\frac{(2+\tau)p^\tau}{j_0+c'}
 \qquad(0<p\le1).
\end{equation}

\section[Relaxation rates and proof of the main theorem]{Relaxation rates and proof of Theorem~\ref{thm:main}}\label{sec:rates-proof}

For the coupling function $f$ constructed in
Section~\ref{sec:construction}, we seek a relaxation rate
$\kappa$ that satisfies the compatibility condition
\eqref{eq:compatibility} and ensures nonnegative
reaction--relaxation dissipation.
We specify the relaxation rates in
Section~\ref{sec:rate-choice}, verify both requirements
in Section~\ref{sec:verification}, and complete the proof
of Theorem~\ref{thm:main} in Section~\ref{sec:main-proof}.

\subsection{Choice of the relaxation rates}\label{sec:rate-choice}

In both regimes, we take a piecewise power-law
relaxation rate of the form
\begin{equation}\label{eq:rate}
 \kappa(p)=\max(1,n_0p)^{\mu_*},
\end{equation}
where $\mu_*$ is given in Table~\ref{tab:targets}
and $n_0>1$ remains to be chosen.
This rate is positive, continuous and piecewise $C^1$,
with one-sided derivatives $0$ and $n_0\mu_*$
at its only breakpoint $p=1/n_0$.

Thus $\mu(p)=p\kappa'(p)/\kappa(p)$ vanishes
for $0<p<1/n_0$ and equals $\mu_*$ for $p>1/n_0$,
with the corresponding one-sided values at $p=1/n_0$.
For $p>1/n_0$, the global bound
$M(p)\le(1+\tau)/2$ from Lemma~\ref{lem:cost}
ensures \eqref{eq:compatibility}.
It therefore remains to verify
\[
 \frac{2M(p)}{1+\tau}
 \le1-\frac{\lambda_0\mu_*}{1+\tau}
 \qquad(0<p\le1/n_0),
\]
where $\lambda_0$ is given in Table~\ref{tab:targets}.
At $p=1/n_0$, this inequality covers both
one-sided values of $\mu$.

Since the majorant in \eqref{eq:majorant} is increasing,
a larger $n_0$ improves the bound on the normalized
gradient cost over $(0,1/n_0]$.
However, it also raises $\kappa(p)$ on the power-law
branch, making \eqref{eq:rateceiling} harder to satisfy.
To meet both requirements, we choose the following
parameters, which we verify in
Section~\ref{sec:verification}.
\begin{enumerate}
\item\label{item:near}
 \emph{Near regime} ($0<\tau\le\min\{\alpha,1/5\}$):
 $\displaystyle
 \lambda_0=1+\tau,\quad
 \mu_*=\frac{1-\tau^2}{2},\quad n_0=56$.
\item\label{item:far}
 \emph{Far regime} ($0<\tau\le\alpha$):
 $\displaystyle
 \lambda_0=\frac{2(1+\tau)}{3},\quad
 \mu_*=\frac{(1-\tau)^2}{2},\quad n_0=25$.
\end{enumerate}

\subsection{Compatibility and reaction--relaxation dissipation}\label{sec:verification}

The key estimates concern the normalized gradient cost
on $(0,1/n_0]$ and the upper bound \eqref{eq:rateceiling}
for $\kappa$ on $[1/n_0,1]$.

\begin{lemma}[Compatibility in both regimes]
\label{lem:rates}
The relaxation rates specified in
Section~\ref{sec:rate-choice} satisfy the compatibility
condition \eqref{eq:compatibility}.
In fact, for $0<\tau\le\alpha<1$, the normalized
gradient cost in \eqref{eq:costformula} satisfies
\begin{align}
 \frac{2M(p)}{1+\tau}
 &\le\frac12
 &&\text{for }0<p\le1/56,\quad \tau\le1/5,
 \label{eq:nearcost}\\
 \frac{2M(p)}{1+\tau}
 &\le1-\frac{(1-\tau)^2}{3}
 &&\text{for }0<p\le1/25.
 \label{eq:farcost}
\end{align}
\end{lemma}
\begin{proof}
By Section~\ref{sec:rate-choice}, \eqref{eq:nearcost} and
\eqref{eq:farcost} imply \eqref{eq:compatibility}, since
$1-\lambda_0\mu_*/(1+\tau)$ equals $(1+\tau^2)/2\ge1/2$
in regime~\ref{item:near} and $1-(1-\tau)^2/3$ in
regime~\ref{item:far}.

By Lemma~\ref{lem:cost}, the majorant
$[L(p)^6R(p,k)]^a$ in \eqref{eq:majorant} is increasing
in $p$, so it suffices to estimate it at $p=1/56$
and $p=1/25$.

\step{Step 1. Bounds on $L$ at the two thresholds}
For $n_0>1$, \eqref{eq:LR} gives
\[
 L(1/n_0)=\frac{1}{2n_0^{1/3}}\left(1+
        \frac{(5n_0+1)(n_0\log n_0-n_0+1)}{3(n_0-1)^2}\right).
\]
The fifth-order Taylor polynomial for the exponential
gives $\exp(1)>163/60$, hence $\exp(3)>20$ and
$\exp(4)>54$. Since $\exp(x)>1+x$ for $x>0$,
\[
 \exp(81/20)>54\cdot\frac{21}{20}>56,\qquad
 \exp(13/4)>20\cdot\frac54=25.
\]
Direct substitution of $\log56<81/20$, $\log25<13/4$,
$56^{1/3}>19/5$ and $25^{1/3}>73/25$ gives
\[
 L(1/56)<\frac{104}{125},\qquad L(1/25)<\frac{89}{100}.
\]
Taking sixth powers yields
\begin{equation}\label{eq:Lvalues}
 L(1/56)^6<\frac{1}{3},\qquad L(1/25)^6<\frac{1}{2}.
\end{equation}

\step{Step 2. The near regime}
Since $\tau\le1/5$, we have $1/3<k<1/2$ and
$a\ge4/15$. We claim that $R(1/56,k)\le2/9$.
By \eqref{eq:LR},
\[
 R(1/56,k)^k\le\frac{2}{1+(1-k)56^k}.
\]
It therefore suffices to prove
\[
 \left(\frac29\right)^k
 +(1-k)\left(\frac{112}{9}\right)^k\ge2.
\]
Since $\frac{\diff}{\diff k}[(1-k)b^k]
=b^k[(1-k)\log b-1]$ for $b>0$ and $\log(112/9)>2$,
the second term is increasing on $[1/3,1/2]$. The left-hand side is therefore
bounded below by
\[
 \sqrt{\frac29}
 +\frac23\left(\frac{112}{9}\right)^{1/3}
 >\frac7{15}+\frac23\cdot\frac{23}{10}=2.
\]

Since $2^{19}<3^{12}$, we have $(2/27)^{4/15}<1/2$.
Thus \eqref{eq:majorant}, \eqref{eq:Lvalues}, and the
bound on $R$ give, for $0<p\le1/56$,
\begingroup
\postdisplaypenalty=10000
\[
 \frac{2M(p)}{1+\tau}
 \le\left(\frac2{27}\right)^a
 \le\left(\frac2{27}\right)^{4/15}<\frac12,
\]
\endgroup
proving \eqref{eq:nearcost}.

\step{Step 3. The far regime}
Let $0<p\le1/25$. Recall that $a=(1-\tau)/3\in(0,1/3)$
and $k=1-2a$.
By \eqref{eq:majorant} and \eqref{eq:Lvalues},
it suffices to show
\[
 \left(\frac{R(1/25,k)}2\right)^a\le1-3a^2.
\]
For every $0<b<1$, the function
$a\mapsto1-3a^2-b^a$ is concave and vanishes at $a=0$.
Hence, to prove $b^a\le1-3a^2$ on $[0,a_0]$, it suffices
to verify it at $a=a_0$.

If $0<a\le1/5$, then $R(1/25,k)\le1$.
Since $2^{-1/5}<22/25$ by $2\cdot22^5>25^5$,
concavity gives $2^{-a}\le1-3a^2$, as required.

Suppose now that $1/5<a<1/3$.
Since $(8/27)^{1/3}=2/3$, the same argument
on $[0,1/3]$ gives $(8/27)^a\le1-3a^2$.
It therefore suffices to prove $R(1/25,k)\le16/27$.
Here $1/3<k<3/5$, and $k\mapsto(1-k)25^k$
is increasing on $[1/3,3/5]$ since $\log25>5/2$. Hence
\[
 (1-k)25^k\ge\frac23\,25^{1/3}>\frac{29}{15}.
\]
By \eqref{eq:LR} and $1/k>5/3$, we obtain
\[
 R(1/25,k)
 \le\left[\frac2{1+(1-k)25^k}\right]^{1/k}
 <\left(\frac{15}{22}\right)^{5/3}
 <\frac{16}{27}.
\]
This proves \eqref{eq:farcost}.
\end{proof}

We next apply Proposition~\ref{prop:reaction}
to the same two relaxation rates.

\begin{lemma}[Reaction--relaxation dissipation in both regimes]
\label{lem:verify-reaction}
For either parameter choice in
Section~\ref{sec:rate-choice}, let $f$ and $\kappa$
be given by \eqref{eq:primitive} and \eqref{eq:rate},
respectively.
Then $\Pi\ge0$ for all $v_1,v_2,v_3,p>0$.
\end{lemma}
\begin{proof}
By \eqref{eq:rate}, $\kappa\ge1$ on $(0,\infty)$ and
$\kappa(p)=\kappa(1)p^{\mu_*}$ for $p\ge1$.
The ratio $\mu_* /(1-\tau)$ equals $(1+\tau)/2$ and
$(1-\tau)/2$ in regimes~\ref{item:near} and
\ref{item:far}, respectively.
Since $\tau\le1/5$ in regime~\ref{item:near}, we have
$0\le\mu_*\le2(1-\tau)/3=1-k$ in both regimes.
It remains to verify \eqref{eq:speedtest}, or equivalently
the upper bound \eqref{eq:rateceiling}, for $0<p\le1$.

\step{Step 1. Bounds on $j_0+c'$}
For $0<p\le1$, a sufficient condition for
\eqref{eq:rateceiling} is
\begin{equation}\label{eq:speedslack}
 (\kappa-1)(j_0+c')\le(2-\tau)p^\tau.
\end{equation}
Indeed, by Lemma~\ref{lem:lower},
$pj_0\le\tau p\le\tau p^\tau$.
Setting $y_p(u)=1-u+up\ge p$, we obtain from
\eqref{eq:c}
\[
 pc'=(1+\tau)\tau p\int_0^1u\,y_p(u)^{\tau-1}\diff u
 \le\frac{(1+\tau)\tau}{2}p^\tau\le\tau p^\tau.
\]
Thus $p(j_0+c')\le2\tau p^\tau$. Adding this bound to
\eqref{eq:speedslack} gives
$(\kappa-1+p)(j_0+c')\le(2+\tau)p^\tau$,
which is equivalent to \eqref{eq:rateceiling}.
Thus \eqref{eq:rateceiling} holds on $(0,1/n_0]$, where $\kappa=1$.

We next estimate $j_0+c'$ on $[1/n_0,1]$.
By \eqref{eq:meanlower} and the arithmetic--geometric
mean inequality, $X_0(p)\ge\sqrt p$.
The Cauchy--Schwarz inequality gives
\[
 I(p)=2\int_0^1\frac{u}{y_p(u)}\diff u
 \le\frac2{\sqrt3}
 \left(\int_0^1y_p(u)^{-2}\diff u\right)^{1/2}
 =\frac2{\sqrt{3p}}.
\]
Combining these bounds with \eqref{eq:j} and
\eqref{eq:powermean}, and using $a<1-\tau$ and
$2/\sqrt3<6/5$, we obtain
\begin{equation}\label{eq:reactionmajor}
 \begin{aligned}
 j_0+c'
 &\le\frac{(1+\tau)\tau}{2}\left[
 p^{-a/2}+
 \left(\frac2{\sqrt3}\right)^{1-\tau}
 p^{-(1-\tau)/2}\right]\\
 &\le\frac{11}{10}(1+\tau)\tau\,p^{-(1-\tau)/2}.
 \end{aligned}
\end{equation}

We use \eqref{eq:reactionmajor} to verify
\eqref{eq:speedtest} directly in the near regime
and the sufficient condition \eqref{eq:speedslack}
in the far regime.

\step{Step 2. The near regime}
For $1/56\le p\le1$, we have
$\kappa(p)=(56p)^{\mu_*}\le\sqrt{56p}$,
since $\mu_*\le1/2$.
Also, $\tau\le1/5$ gives $(1+\tau)\tau\le6/25$.
Using $Z'j_0=j_0+c'$ from \eqref{eq:Lambda}
and the bound \eqref{eq:reactionmajor}, we obtain
\[
 \begin{aligned}
 (\kappa Z'+p-1)j_0
 &\le\kappa(j_0+c')\\
 &\le\frac{11}{10}\sqrt{56}\,\frac6{25}\,p^{\tau/2}\\
 &<2p^{\tau/2}\le1+p^\tau\le c(p)+p^\tau,
 \end{aligned}
\]
where the strict inequality follows from
$\sqrt{56}<15/2$ and
$\frac{11}{10}\cdot\frac{15}{2}\cdot\frac6{25}=\frac{99}{50}<2$.
This proves \eqref{eq:speedtest} in the near regime.

\step{Step 3. The far regime}
For $1/25\le p\le1$, set $z=5\sqrt p\in[1,5]$.
By \eqref{eq:rate} and the concavity of
$z\mapsto z^{(1-\tau)^2}$,
\[
 \kappa(p)-1=z^{(1-\tau)^2}-1
 \le(1-\tau)^2(z-1).
\]
Using \eqref{eq:reactionmajor} and $p=(z/5)^2$,
we obtain
\[
 \begin{aligned}
 \frac{(\kappa-1)(j_0+c')}{p^\tau}
 &\le\frac{11}{10}(1+\tau)\tau(1-\tau)^2
 5^{1+\tau}\frac{z-1}{z^{1+\tau}}\\
 &\le\frac{11}{2}\tau(1-\tau)^2
 \left(\frac{5\tau}{1+\tau}\right)^\tau,
 \end{aligned}
\]
where we used
\[
 \max_{z\ge1}\frac{z-1}{z^{1+\tau}}
 =\frac{\tau^\tau}{(1+\tau)^{1+\tau}},
 \qquad\text{attained at }z=\frac{1+\tau}{\tau}.
\]

By the weighted arithmetic--geometric mean inequality,
\[
 \begin{aligned}
 (1-\tau)\left(\frac{5\tau}{1+\tau}\right)^\tau
 &\le(1-\tau)\left(1-\tau+
 \frac{5\tau^2}{1+\tau}\right)\\
 &=\frac{1-\tau(1-2\tau)^2}{1+\tau}
 \le\frac1{1+\tau}.
 \end{aligned}
\]
Since $\tau(1-\tau)\le1/4$ and
$(1+\tau)(2-\tau)\ge2$, we conclude that
\[
 \frac{(\kappa-1)(j_0+c')}{p^\tau}
 \le\frac{11}{8(1+\tau)}<2-\tau.
\]

This proves \eqref{eq:speedslack} in the far regime.
Thus \eqref{eq:speedtest} holds in both regimes,
and Proposition~\ref{prop:reaction} gives $\Pi\ge0$.
\end{proof}

\subsection[Proof of the main theorem]%
{Proof of Theorem~\ref{thm:main}}\label{sec:main-proof}

Choose $(\tau,\lambda,\chi,e)$ and the target pair
$(\lambda_0,\mu_*)$ as in Lemma~\ref{lem:near}
for $1<\beta<3/2$ and Lemma~\ref{lem:far}
for $\beta\ge3/2$.
In both regimes, $0<\tau\le\alpha$ and
$\lambda\ge\lambda_0>0$.
Let $f$ be given by \eqref{eq:primitive} with this
value of $\tau$, and let $\kappa$ be the corresponding
relaxation rate from Section~\ref{sec:rate-choice}.

By Sections~\ref{sec:multiplier-cost}
and~\ref{sec:rate-choice}, $f$ and $\kappa$ satisfy
the regularity and positivity assumptions of
Proposition~\ref{prop:criterion}.
Condition~(i) holds by Section~\ref{sec:multiplier-cost},
with $\rho$ and $M$ given by \eqref{eq:K} and
\eqref{eq:costformula}, respectively.
Lemma~\ref{lem:verify-reaction} gives condition~(ii).
For condition~(iii), Lemma~\ref{lem:rates} establishes
\eqref{eq:compatibility}.
Since $\lambda\ge\lambda_0$, Lemma~\ref{lem:trade},
together with Lemma~\ref{lem:near} or
Lemma~\ref{lem:far}, yields
\begingroup
\postdisplaypenalty=10000
\[
 \QQ(p,r;h,B)\ge\QQ_*(r;h,B)\ge\delta h^2
\]
\endgroup
for all $p,r>0$ and $h,B\in\R$.
In the near regime we may take $\delta=H-1>0$,
while in the far regime Lemma~\ref{lem:far} gives
the stronger lower bound $\delta(h^2+B^2)$
for some $\delta>0$.
The estimate holds for both one-sided values of $\mu$
at $p=1/n_0$.

Let $u^0$ satisfy \eqref{eq:data}.
As noted in Section~\ref{sec:boundary}, the forward
orbit of $u^0$ is precompact, and its $\omega$-limit
set is nonempty, compact and invariant.
Proposition~\ref{prop:criterion} therefore rules out
$\omega(u^0)\subset\mathcal X_{++}$.
Since $u_1^0\not\equiv0$, Proposition~\ref{prop:boundary}
yields $\omega(u^0)=\{E_1\}$.
Precompactness now gives
$u(\cdot,t)\to E_1=(\theta_{d_1},0,0)$
in $\mathcal X$ as $t\to\infty$,
which is precisely \eqref{eq:limit}.\qed

\pdfbookmark[1]{Disclosure}{disclosure}
\section*{Disclosure}
Generative AI was used in developing the mathematical argument,
checking calculations, and preparing the text. Symbolic computation
assisted in finding and checking the polynomial identities. The
expansions used to establish positivity are displayed in the proof
of Lemma~\ref{lem:far}.

\pdfbookmark[1]{References}{references}

\end{document}